\documentclass[11pt,leqno,twoside]{amsart}
\usepackage[T1]{fontenc}
\usepackage{amsmath,amssymb,mathtools}
\usepackage{lmodern}
\usepackage{mathptmx}
\usepackage[margin=1.1in]{geometry}
\usepackage{microtype}
\usepackage[colorlinks=true,linkcolor=blue,citecolor=blue,urlcolor=blue]{hyperref}

\newtheorem{theorem}{Theorem}[section]
\newtheorem{corollary}[theorem]{Corollary}
\newtheorem{lemma}[theorem]{Lemma}
\newtheorem{proposition}[theorem]{Proposition}
\theoremstyle{definition}

\newtheorem{example}[theorem]{Example}
\theoremstyle{remark}
\newtheorem{remark}[theorem]{Remark}
\numberwithin{equation}{section}

\newcommand{\R}{\mathbb{R}}

\newcommand{\Z}{\mathbb{Z}}
\newcommand{\IH}{\mathrm{IH}}
\newcommand{\Span}{\mathrm{span}}
\newcommand{\sgn}{\mathrm{sign}}
\newcommand{\cA}{\mathcal A}
\newcommand{\cL}{\mathcal L}
\newcommand{\cF}{\mathcal F}
\newcommand{\cM}{\mathcal M}
\newcommand{\Gr}{\operatorname{Gr}}
\newcommand{\Sym}{\operatorname{Sym}}
\newcommand{\im}{\operatorname{im}}

\begin{document}
\title{Signatures of complete fans}

\author{Lauren\c{t}iu Maxim}
\address{L. Maxim, Department of Mathematics, University of Wisconsin-Madison, 480 Lincoln Drive, Madison WI 53706-1388, USA, \newline and \newline Institute of Mathematics of the Romanian Academy, P.O. Box 1-764, 70700 Bucharest, ROMANIA}
\email{maxim@math.wisc.edu}

\author{Jacob Wood}
\address{J. Wood, Department of Mathematics, University of Wisconsin-Madison, 480 Lincoln Drive, Madison WI 53706-1388, USA}
\email{jbwood2@wisc.edu}

\begin{abstract}
We prove that the signature of the middle intersection pairing
of any complete real fan is equal to the value of its
$h$-polynomial at $-1$, without any rationality or projectivity
assumption. We interpret this identity as a combinatorial
Hodge index theorem and express the signature in terms of
Stanley's $g$-polynomials.

We also prove a local Hodge index theorem relating the
signatures of the middle intersection pairings on the
multiplicity spaces in the decomposition theorem to the
local $h$-polynomials associated to a subdivision of a fan.
We deduce the projective case from Karu's relative
Hodge--Riemann relations and the general case from the
global Hodge index theorem.

As an application, we prove that the local intersection
pairings associated to semismall subdivisions into simplicial
cones are definite, removing the projectivity assumption
in Karu's argument. We also obtain a combinatorial formula
for the dimensions of the multiplicity spaces.
\end{abstract}

\date{\today}

\subjclass[2020]{Primary 52B40, 14M25. Secondary 05E45, 32S60}

\keywords{Complete fans, combinatorial intersection cohomology,
signature, Hodge--Riemann relations, local $h$-polynomials}

\maketitle

\section{Introduction}
Let $\Sigma$ be a complete fan, not necessarily rational, in an
$n$-dimensional real vector space $V$, and denote by
$\IH^\bullet(\Sigma)$ its combinatorial intersection cohomology.
Throughout this paper we work with real coefficients.

When $n$ is even, the intersection pairing on the middle
intersection cohomology group $\IH^n(\Sigma)$ is symmetric
and nondegenerate, and we denote its signature by $\sgn(\Sigma)$.
Since $\IH^\bullet(\Sigma)$ is concentrated in even degrees
\cite{BBFK,BL}, the middle intersection cohomology group
vanishes for $n$ odd, in which case we set $\sgn(\Sigma)=0$.

In order to relate the signature of $\Sigma$ to the dimensions
of its intersection cohomology groups, we recall that the
$h$-polynomial of $\Sigma$ is defined by
\[
 h_\Sigma(t)=\sum_{j=0}^n b_j(\Sigma)t^j,
 \]
 where $b_j(\Sigma)=\dim_\R\IH^{2j}(\Sigma)$. 

If $\Sigma$ is projective, i.e., the normal fan of a polytope,
the Hodge--Riemann
relations \cite{KaruHL,BLHR} express its signature as the alternating
sum of the $b_j(\Sigma)$. The second author computed this sum in
terms of the faces of the polytope in \cite{Wood}. For complete
simplicial fans, Bressler--Robayo Bargans \cite[Theorem~6.3]{BRB}
proved the signature identity by studying star subdivisions.
Our first result extends these two cases to all complete fans.

\begin{theorem}\label{thm1}
For every complete real fan $\Sigma$,
\begin{equation}\label{eq1}
 \sgn(\Sigma)=h_\Sigma(-1)
            =\sum_{j=0}^n(-1)^j\dim_\R\IH^{2j}(\Sigma).
\end{equation}
\end{theorem}

Our approach is motivated by the proof of the analogous result
for complete toric varieties in \cite{MW}, where the
first author reduces the problem to the projective case by means
of a toric resolution with projective domain. By the toric
decomposition theorem of de Cataldo--Migliorini--Musta\c{t}\u{a}
\cite{dCMM}, the cohomology of the resolution is a direct sum of
shifted copies of the intersection cohomology of the orbit closures
in the original variety. A local Hodge index theorem then allows
one to express the signature of the resolution as a weighted sum
of the signatures of these orbit closures, with weights computed
as alternating sums of the corresponding multiplicities in the
decomposition theorem.

For a real fan $\Sigma$, the quotient star $\Sigma_\sigma$ of a cone $\sigma\in\Sigma$
plays the role of the corresponding orbit closure. It consists
of the images of the cones containing $\sigma$ under the projection
$V\to V/\Span(\sigma)$. If $\Sigma$ is complete, so is
$\Sigma_\sigma$, of dimension $n-d_\sigma$, where $d_\sigma=\dim\sigma$.

Let $\pi\colon\widehat\Sigma\to\Sigma$ be a subdivision.
By the decomposition theorem for pure sheaves on fans
\cite[Theorems~2.4 and~2.5]{BBFK}, \cite[Theorems~5.3 and~5.6]{BL},
the intersection cohomology of $\widehat\Sigma$ is a direct sum
of shifted copies of the intersection cohomology of the quotient
stars $\Sigma_\sigma$. Following \cite{KaruRel}, we denote
by $W_\sigma$ the graded multiplicity space corresponding to
$\sigma\in\Sigma$. 
Its dimension in degree $2j$, that is, $\dim_\R W_\sigma^{2j}$, counts the copies of the
intersection cohomology of $\Sigma_\sigma$ shifted up by $2j$
degrees in this decomposition. We collect these multiplicities
in the polynomial
\[
 \lambda_{\pi,\sigma}(t)=\sum_{j\ge0}\dim_\R W_\sigma^{2j}\,t^j.
\]
For $\sigma\ne0$, this is the local $h$-polynomial of the
subdivision induced by $\widehat\Sigma$ on a hyperplane section
of $\sigma$, in the sense of Stanley \cite{StanleyLocal} and
Katz--Stapledon \cite{KS}, as shown by Tsang \cite{Tsang}
(see also Section~\ref{sec:stanley}).

Since $\Sigma$ is complete, so are its subdivision $\widehat\Sigma$
and its quotient stars $\Sigma_\sigma$. In terms of their
$h$-polynomials, the above decomposition yields
\begin{equation}
 h_{\widehat\Sigma}(t)=
 \sum_{\sigma\in\Sigma}\lambda_{\pi,\sigma}(t)h_{\Sigma_\sigma}(t).
\end{equation}
For the zero cone, $\Sigma_0=\Sigma$ and $W_0=\R$ in degree zero,
so the corresponding term in the sum is $h_\Sigma(t)$.

Each $W_\sigma$ carries a local intersection pairing $B_\sigma$.
In Section~\ref{sec:subdivision} we use Karu's perverse filtration
\cite{KaruRel} to prove the corresponding signature formula
\begin{equation}
 \sgn(\widehat\Sigma)=\sum_{\sigma\in\Sigma}
 \sgn(W_\sigma^{d_\sigma},B_\sigma)\,\sgn(\Sigma_\sigma).
\end{equation}
Both $W_\sigma$ and its pairing depend only on the subdivision
of $\sigma$ in its linear span. Our second result is the following local
Hodge index formula.

\begin{theorem}\label{thm2}
Let $\Sigma$ be a real fan, not necessarily complete, and let
$\pi\colon\widehat\Sigma\to\Sigma$ be a subdivision of $\Sigma$.
For each cone $\sigma\in\Sigma$ of dimension $d_\sigma$, we have
\begin{equation}\label{eq2}
 \sgn(W_\sigma^{d_\sigma},B_\sigma)=\lambda_{\pi,\sigma}(-1).
\end{equation}
\end{theorem}

For a projective subdivision, \eqref{eq2} follows from Karu's
relative Hard Lefschetz theorem and Hodge--Riemann relations
\cite[Theorems~1.1, 1.2 and~1.3]{KaruRel}. In Section~\ref{sec:global}
we choose a subdivision for which $\widehat\Sigma$ is a projective
fan. The local formula then allows us to deduce Theorem~\ref{thm1}
from the projective case by induction on dimension, since each
$\Sigma_\sigma$ with $\sigma\ne0$ has smaller dimension than $\Sigma$.
We then deduce Theorem~\ref{thm2} from
Theorem~\ref{thm1} by induction on the dimension of $\sigma$.
The key observation is that any subdivision of $\sigma$ extends
to a subdivision of a complete fan having $\sigma$ as a maximal
cone, in such a way that only $\sigma$ and its proper faces
contribute to the two subdivision formulas.

In Section~\ref{sec:stanley} we combine Theorem~\ref{thm1}
with Stanley's expression for the $h$-polynomial of a complete
fan in terms of the $g$-polynomials of its cones \cite{Stanley}.
More explicitly, for each nonzero cone $\sigma\in\Sigma$, let
$g_\sigma(t)$ denote Stanley's $g$-polynomial of a hyperplane
section of $\sigma$, and set $g_0(t)=1$. Specializing Stanley's
formula at $t=-1$, we obtain the following expression for the
signature of a complete fan $\Sigma$ of dimension $n$ in terms
of the face lattices of its cones:
\begin{equation}
 \sgn(\Sigma)=\sum_{\sigma\in\Sigma}
              (-2)^{n-d_\sigma}g_\sigma(-1).
\end{equation}
This generalizes the signature formula obtained by the second
author in \cite{Wood} for projective fans to arbitrary complete
fans.

In Section~\ref{sec:hodge} we interpret Theorem~\ref{thm1}
as a combinatorial Hodge index theorem.
An application of our local Hodge index theorem (Theorem~\ref{thm2}) to
semismall subdivisions is presented in Section~\ref{sec:sign}.
As observed by Karu \cite{KaruRel}, if
$\pi\colon\widehat\Sigma\to\Sigma$ is a projective
semismall subdivision with $\widehat\Sigma$ simplicial,
the relative Hodge--Riemann relations imply that the local
intersection pairings are definite. Theorem~\ref{thm2}
allows us to remove the projectivity assumption. Moreover, we compute the ranks of these pairings by counting
the cones for which equality holds in the defining inequality
for a semismall subdivision. 
Finally, Section~\ref{sec:examples} shows how star
subdivisions affect the signature and how small simplicial
subdivisions can be used to compute the $h$-polynomial
and the signature of nonsimplicial fans.

\subsection{Acknowledgments}  The first author acknowledges support from the Simons
Foundation (award MPS-TSM-00007095).

\section{Intersection cohomology and duality}\label{sec:basics}

\subsection{Cones and polynomial functions}

Let $V$ be an $n$-dimensional real vector space. By a cone
in $V$ we mean a convex polyhedral cone
\[
 \sigma=\{a_1v_1+\cdots+a_rv_r\mid a_1,\ldots,a_r\in\R_{\ge0}\}
\]
for some $v_1,\ldots,v_r\in V$. We assume that every cone is
pointed, i.e., that it contains no nonzero linear subspace.
The dimension $d_\sigma$ of $\sigma$ is the dimension of its
linear span $\Span(\sigma)$ in $V$. The interior of $\sigma$
in $\Span(\sigma)$ is called its relative interior and is
denoted by $\operatorname{relint}\sigma$.

A subset $\tau\subseteq\sigma$ is a face of $\sigma$ if there
exists a linear function $\ell\colon V\to\R$ such that
$\ell(x)\ge0$ for all $x\in\sigma$ and $\tau=\sigma\cap\ker\ell$.
We use the notation $\tau\preceq\sigma$ to indicate that $\tau$
is a face of $\sigma$, and $\tau\prec\sigma$ if, in addition,
$\tau\ne\sigma$. In the latter case, $\tau$ is called a proper
face of $\sigma$.

A ray is a one-dimensional cone. The rays of a cone $\sigma$
are its one-dimensional faces. Any nonzero vector $v$ on a
ray $\rho$ is called a generator of $\rho$. A cone $\sigma$ is simplicial if the vectors
obtained by choosing one generator for each of its rays are
linearly independent. 

A fan $\Sigma$ in $V$ is a finite collection of cones in $V$
closed under taking faces, so that the intersection of any
two cones of $\Sigma$ is a face of both. A fan is simplicial
if each of its cones is simplicial. The support of $\Sigma$ is
\[
 |\Sigma|=\bigcup_{\sigma\in\Sigma}\sigma,
\]
and $\Sigma$ is complete if $|\Sigma|=V$. A subfan of $\Sigma$
is a subcollection of its cones which is itself a fan.

The support $|\Sigma|$ carries the topology induced by $V$.
We also regard the fan $\Sigma$ itself as a topological space,
whose points are the cones of $\Sigma$. A subset $U\subseteq\Sigma$
is open if, whenever it contains a cone, it also contains every
face of that cone. Thus the open sets are the subfans of $\Sigma$.
In particular, the smallest open neighborhood of a cone
$\sigma\in\Sigma$ is the fan
\[
 [\sigma]=\{\tau\in\Sigma\mid\tau\preceq\sigma\}
\]
consisting of $\sigma$ and all its faces. We denote by
$\partial\sigma$ the subfan of $[\sigma]$ consisting of all
proper faces of $\sigma$.

Let $A=\Sym(V^*)$ be the ring of polynomial functions on $V$ and
$A_\sigma=\Sym((\Span(\sigma))^*)$ the corresponding ring on
$\Span(\sigma)$. We assign degree $2$ to linear functions, so a
homogeneous polynomial of ordinary degree $k$ has degree $2k$.
For $\tau\preceq\sigma$, restriction of polynomial functions
defines a homomorphism of graded rings $A_\sigma\to A_\tau$.

We denote by $\cA_\Sigma$ the sheaf of conewise polynomial
functions on $\Sigma$. By definition, a section over a subfan
$U\subseteq\Sigma$ is a continuous function on $|U|$ whose
restriction to each cone $\sigma\in U$ agrees with a polynomial
$f_\sigma\in A_\sigma$. In other words,
\[
 \cA_\Sigma(U)=
 \{(f_\sigma)_{\sigma\in U}\in\prod_{\sigma\in U}A_\sigma \mid
 f_\sigma|_{\Span(\tau)}=f_\tau\ \text{for }\tau\preceq\sigma\}.
\]
The restriction maps of $\cA_\Sigma$ are the usual restrictions
of functions. A section over $[\sigma]$ is uniquely specified by the polynomial
$f_\sigma$, since the polynomial on each face of $\sigma$ is
its restriction to the linear span of that face. As $[\sigma]$
is the smallest open neighborhood of $\sigma$, the stalk of
$\cA_\Sigma$ at $\sigma$ is therefore
\[
 (\cA_\Sigma)_\sigma=\cA_\Sigma([\sigma])\simeq A_\sigma.
\]
Restriction of polynomial functions on $V$ to
$|U|$ makes $\cA_\Sigma(U)$ a graded $A$-algebra. Its elements
of degree $2$ are the conewise linear functions on $|U|$.

Suppose now that $\Sigma$ is complete. Since every maximal cone
$\sigma\in\Sigma$ has dimension $n$, a conewise linear function
$\ell\colon V\to\R$ agrees on $\sigma$ with a unique linear
function $\ell_\sigma\colon V\to\R$. We say that $\ell$ is
strictly convex on $\Sigma$ if, for every maximal cone
$\sigma\in\Sigma$,
\[
 \ell(x)>\ell_\sigma(x)\quad\text{for all }x\in V\setminus\sigma.
\]
In particular, since every point of $V$ belongs to a maximal
cone of $\Sigma$, we have
\[
 \ell(x)=\max_{\substack{\sigma\in\Sigma\\\dim\sigma=n}}
             \ell_\sigma(x),
\]
so $\ell$ is convex on $V$, that is, \[
 \ell(tx+(1-t)y)\le t\ell(x)+(1-t)\ell(y)
\]
for all $x,y\in V$ and $t\in[0,1]$. 

A complete fan $\Sigma$ is called projective if it admits a
strictly convex conewise linear function. Equivalently, $\Sigma$
is the normal fan of a full-dimensional polytope in $V^*$.

\subsection{Pure sheaves}
Let $\cF$ be a sheaf of graded $\cA_\Sigma$-modules. For each
$\sigma\in\Sigma$, its stalk $\cF_\sigma=\cF([\sigma])$ is a
graded $A_\sigma$-module. We call $\cF$ pure if it satisfies the following two conditions:
\begin{enumerate}
\item[(i)] For each $\sigma\in\Sigma$, the stalk $\cF_\sigma$
is a free $A_\sigma$-module with a finite homogeneous basis.
\item[(ii)] The sheaf $\cF$ is flabby, i.e., every section
of $\cF$ over a subfan of $\Sigma$ extends to a global section.
\end{enumerate}

In particular, for a pure sheaf $\cF$ and a nonzero cone
$\sigma\in\Sigma$, restriction to the boundary of $\sigma$
is a surjection of graded $A_\sigma$-modules
\[
 \cF_\sigma\longrightarrow\cF(\partial\sigma),
\]
where $A_\sigma$ acts on boundary sections by restriction of
polynomials to the proper faces of $\sigma$. In the construction
of the minimal extension sheaf in the next subsection, we will
require that $\cF_\sigma$ has as few free generators as possible
in each degree. We explain what this means in algebraic terms.

Let $R$ denote either $A$ or $A_\sigma$. For a graded $R$-module
$D$, let
\[
 \overline D=D/R^{>0}D,
\]
where $R^{>0}$ is the ideal generated by the linear functions.
Since $R/R^{>0}=\R$, the quotient $\overline D$ is a graded
real vector space. Any homogeneous generating set of $D$ over
$R$ maps to a spanning set of $\overline D$ over $\R$. Thus at
least $\dim_\R(\overline D)^k$ generators of degree $k$ are
needed for each $k$.

A minimal free cover of $D$ is a degree-preserving surjection
$F\to D$ from a graded free $R$-module such that the induced map
$\overline F\to\overline D$ is an isomorphism. Since a homogeneous
basis of $F$ over $R$ reduces to a basis of $\overline F$ over
$\R$ in the same degrees, a minimal free cover realizes the minimum number of generators in each degree.

To construct such a cover for a finitely generated graded
$R$-module $D$, we choose a homogeneous basis
$\bar e_1,\ldots,\bar e_r$ of $\overline D$ over $\R$ and
lift its elements to $e_1,\ldots,e_r\in D$ of the same degrees.
By the graded Nakayama lemma, these lifts generate $D$ over $R$.
Hence the map
\[
 R\otimes_\R\overline D\longrightarrow D,\quad
 a\otimes\bar e_i\longmapsto ae_i,
\]
is surjective. Its reduction is the identity on $\overline D$,
so it is a minimal free cover of $D$.

\subsection{Minimal extension sheaves and intersection cohomology}
For each cone $\sigma\in\Sigma$, there is an indecomposable pure
sheaf $\cL^\sigma$ on $\Sigma$, unique up to isomorphism, with
the following properties
\cite[Proposition~5.2]{BL}, \cite[Remark~2.2]{BBFKdual}:
\begin{enumerate}
\item Its support is
$\operatorname{supp}\cL^\sigma=\{\tau\in\Sigma\mid \sigma\preceq\tau\}$.
\item Its stalk at $\sigma$ is $A_\sigma$, with generator $1$
in degree zero.
\item For every $\tau\succ\sigma$, the restriction map
\[
 (\cL^\sigma)_\tau\longrightarrow\cL^\sigma(\partial\tau)
\]
is a minimal free cover of $\cL^\sigma(\partial\tau)$ over $A_\tau$.
\end{enumerate}
These properties allow us to construct $\cL^\sigma$ inductively
on the dimension of the cones containing $\sigma$, starting
with the stalk at $\sigma$.

For $\sigma=0$, we obtain the minimal extension sheaf
$\cL_\Sigma:=\cL^0$ of $\Sigma$, whose stalk at the zero cone
is $(\cL_\Sigma)_0=A_0=\R$, concentrated in degree zero. 
Following \cite{BBFK,BL,KaruRel}, we define the combinatorial
intersection cohomology of $\Sigma$ with real coefficients by
\[
 \IH^\bullet(\Sigma)=\overline{\cL_\Sigma(\Sigma)}
 =\cL_\Sigma(\Sigma)/A^{>0}\cL_\Sigma(\Sigma).
\]

Since the polynomial rings $A_\tau$ are concentrated in
nonnegative even degrees, the same holds for the stalks of
$\cL^\sigma$, by induction using the minimal free covers in (3).
This property passes to global sections and their reduction.
In particular,
$\IH^k(\Sigma)=0$ for $k$ odd or negative. 
Moreover, for every $\tau\ne0$, minimality of the free cover
in (3) for $\sigma=0$ implies that
\[
 \overline{(\cL_\Sigma)_\tau}\overset{\sim}{\longrightarrow}
 \overline{\cL_\Sigma(\partial\tau)}.
\]
Since reduction modulo positive-degree polynomials leaves
degree zero unchanged for modules concentrated in nonnegative
degrees, restriction is an isomorphism in degree zero.
Thus any value at the zero cone extends uniquely to a global
section of degree zero, so $\IH^0(\Sigma)=\R$.

More generally, the reduced global sections of $\cL^\sigma$
compute the intersection cohomology of the quotient star of
$\sigma$. Namely, let $q_\sigma\colon V\to V/\Span(\sigma)$
be the quotient map. The quotient star of $\sigma$ is the fan
\[
 \Sigma_\sigma=\{q_\sigma(\tau)\mid \sigma\preceq\tau\in\Sigma\}.
\]
In particular, $\Sigma_0=\Sigma$. If $\Sigma$ is complete,
then $\Sigma_\sigma$ is complete of dimension $n-d_\sigma$.
By \cite[Remark~2.2(3)]{BBFKdual}, we have an isomorphism
of graded real vector spaces
\begin{equation}\label{eq3}
 \overline{\cL^\sigma(\Sigma)}\simeq\IH^\bullet(\Sigma_\sigma).
\end{equation}

\subsection{Intersection pairings}

Let $\Sigma$ be a complete fan of dimension $n$. The module
$\cL_\Sigma(\Sigma)$ is free over $A$ \cite[Theorem~4.7]{BL}.
Fix a volume form on $V$, i.e., a nonzero element of
$\bigwedge^n V^*$. 
The canonical self-duality of $\cL_\Sigma$ induces a perfect
intersection pairing \cite[Theorems~4.2 and~4.4]{BBFKdual}
\[
 B_\Sigma\colon\IH^i(\Sigma)\times\IH^{2n-i}(\Sigma)
 \longrightarrow\R.
\]
When $n$ is even, the intersection pairing on
$\IH^n(\Sigma)$ is symmetric, see 
\cite{BBFKdual}.
In dimension zero we use the normalization $B_\Sigma(1,1)=1$.

For the local signature calculation, let $\sigma$ be a cone
of dimension $s$ and let $\Phi$ be a fan in $\Span(\sigma)$
with support $\sigma$. Consider the subfan
\[
 \partial\Phi=\{\tau\in\Phi\mid \tau\subseteq\nu
                    \text{ for some }\nu\prec\sigma\}.
\]
The relative intersection cohomology of $\Phi$ is defined by
\[
 \begin{aligned}
 \cL_\Phi(\Phi,\partial\Phi)
 &=\ker\bigl(\cL_\Phi(\Phi)\longrightarrow
                   \cL_\Phi(\partial\Phi)\bigr),\\
 \IH^\bullet(\Phi,\partial\Phi)
 &=\overline{\cL_\Phi(\Phi,\partial\Phi)},
 \end{aligned}
\]
where reduction is taken modulo $A_\sigma^{>0}$.
Relative Poincar\'e duality \cite[Theorem~4.4]{BBFKdual}
asserts that the intersection pairing
\[
 \langle-,-\rangle_\Phi\colon
 \IH^i(\Phi,\partial\Phi)\times\IH^{2s-i}(\Phi)
 \longrightarrow\R
\]
is perfect. Moreover, denoting by
\[
 j\colon\IH^\bullet(\Phi,\partial\Phi)\longrightarrow
 \IH^\bullet(\Phi)
\]
the natural map, we have by \cite[Section~3.8]{KaruRel} that
\[
 \langle u,jv\rangle_\Phi=\langle v,ju\rangle_\Phi
\]
for all $u\in\IH^i(\Phi,\partial\Phi)$ and
$v\in\IH^{2s-i}(\Phi,\partial\Phi)$.

We will use the compatibility of both intersection pairings
with multiplication by conewise polynomial functions
\cite[Proposition~5.2]{BLHR}. In particular, if $\ell$ and
$\widehat\ell$ are conewise linear functions on $\Sigma$ and
$\Phi$, respectively, then
\[
 B_\Sigma(\ell x,y)=B_\Sigma(x,\ell y),\quad
 \langle\widehat\ell u,v\rangle_\Phi
 =\langle u,\widehat\ell v\rangle_\Phi
\]
for $x\in\IH^i(\Sigma)$, $y\in\IH^{2n-i-2}(\Sigma)$,
$u\in\IH^i(\Phi,\partial\Phi)$ and $v\in\IH^{2s-i-2}(\Phi)$.

\section{The decomposition under subdivision}\label{sec:subdivision}
Let $\Sigma$ be a fan in $V$. A fan $\widehat\Sigma$ subdivides
$\Sigma$ if each cone of $\widehat\Sigma$ lies in a cone of
$\Sigma$ and each cone of $\Sigma$ is a union of cones of
$\widehat\Sigma$. In particular, $|\widehat\Sigma|=|\Sigma|$. We denote by
$\pi\colon\widehat\Sigma\to\Sigma$ the map sending each cone to
the smallest cone of $\Sigma$ which contains it. Thus for
$\sigma\in\Sigma$ the subdivision of $\sigma$ and its boundary
are the two subfans
\[
 \widehat\sigma:=\pi^{-1}[\sigma]
       =\{\gamma\in\widehat\Sigma\mid \gamma\subseteq\sigma\},
 \quad
 \partial\widehat\sigma=\pi^{-1}(\partial\sigma).
\]
Equivalently, $\pi(\gamma)=\sigma$ if and only if
$\operatorname{relint}\gamma\subseteq\operatorname{relint}\sigma$.
We regard $\widehat\sigma$ as a fan in $\Span(\sigma)$.
In this section we require completeness only in
Subsection~\ref{sec:filtration}.

\subsection{The multiplicity spaces}
We first describe the multiplicity spaces $W_\sigma$ of the
Introduction as subspaces of $\IH^\bullet(\widehat\sigma)$.
This will allow us to define the local intersection pairing
on $W_\sigma$ by means of relative Poincar\'e duality.

Consider the direct image $\cF=\pi_*\cL_{\widehat\Sigma}$,
defined on each subfan $U\subseteq\Sigma$ by
\[
 \cF(U)=\cL_{\widehat\Sigma}(\pi^{-1}U).
\]
Since every conewise polynomial function on $U$ is also
conewise polynomial on $\pi^{-1}U$, the direct image $\cF$
is a sheaf of graded $\cA_\Sigma$-modules.
By \cite[Theorem~5.6]{BL}, $\cF$ is pure and
$R^i\pi_*\cL_{\widehat\Sigma}=0$ for $i>0$.

The decomposition theorem for pure sheaves
\cite[Theorems~2.4 and~2.5]{BBFK}, \cite[Theorem~5.3]{BL}
asserts that there is an isomorphism of graded
$\cA_\Sigma$-modules
\begin{equation}\label{eq4}
 \pi_*\cL_{\widehat\Sigma}\simeq
 \bigoplus_{\sigma\in\Sigma}W_\sigma\otimes_\R\cL^\sigma,
\end{equation}
where $W_\sigma$ is a finite-dimensional graded real vector
space, called the multiplicity space of $\cL^\sigma$.
In particular, $\dim_\R W_\sigma^i$ counts the copies of $\cL^\sigma$
shifted up by $i$ degrees in the decomposition \eqref{eq4}.

Although the decomposition \eqref{eq4} is noncanonical, the
multiplicity spaces admit an intrinsic description in terms
of the restriction maps of $\cF$. Namely, by
\cite[Theorem~2.4]{BBFK}, \cite[Lemma~2.6]{KaruRel},
we may take
\begin{equation}\label{eq5}
 W_\sigma=\ker\bigl(\overline{\cF_\sigma}\longrightarrow
                           \overline{\cF(\partial\sigma)}\bigr),
\end{equation}
where both modules are reduced modulo $A_\sigma^{>0}$.
To see this, consider the restriction to $\partial\sigma$
on each summand of \eqref{eq4}. If $\tau\not\preceq\sigma$,
then $\cL^\tau$ vanishes on $[\sigma]$. If $\tau\prec\sigma$,
the restriction
\[
 (\cL^\tau)_\sigma\longrightarrow\cL^\tau(\partial\sigma)
\]
is a minimal free cover, hence an isomorphism after reduction.
Finally, for $\tau=\sigma$, we have
\[
 (\cL^\sigma)_\sigma=A_\sigma,\quad
 \cL^\sigma(\partial\sigma)=0.
\]
Thus the kernel in \eqref{eq5} is isomorphic to
$W_\sigma\otimes_\R\overline{A_\sigma}=W_\sigma$.

We now relate \eqref{eq5} to the intersection cohomology of
the subfan $\widehat\sigma=\pi^{-1}[\sigma]$ of $\widehat\Sigma$. Since the restriction of $\cL_{\widehat\Sigma}$
to $\widehat\sigma$ satisfies the defining properties of
$\cL_{\widehat\sigma}$, we have
\[
 \cF_\sigma=\cL_{\widehat\sigma}(\widehat\sigma),\quad
 \cF(\partial\sigma)=\cL_{\widehat\sigma}(\partial\widehat\sigma).
\]
In particular, $W_\sigma$ is a graded subspace of
$\overline{\cF_\sigma}=\IH^\bullet(\widehat\sigma)$ and is
therefore concentrated in nonnegative even degrees.

Since $\cF$ is flabby, the restriction map
$\cF_\sigma\to\cF(\partial\sigma)$ is surjective,
so we obtain the short exact sequence
\[
 0\longrightarrow
 \cL_{\widehat\sigma}(\widehat\sigma,\partial\widehat\sigma)
 \longrightarrow\cF_\sigma\longrightarrow
 \cF(\partial\sigma)\longrightarrow0.
\]
Tensoring over $A_\sigma$ with $A_\sigma/A_\sigma^{>0}=\R$,
and using right exactness of the tensor product, we obtain
the exact sequence
\[
 \IH^\bullet(\widehat\sigma,\partial\widehat\sigma)
 \overset{j_\sigma}{\longrightarrow}\IH^\bullet(\widehat\sigma)
 \longrightarrow\overline{\cF(\partial\sigma)}
 \longrightarrow0,
\]
where $j_\sigma$ is induced by the inclusion of sections
vanishing on the boundary into all sections. Comparing with
\eqref{eq5}, we conclude that
\begin{equation}\label{eq6}
 W_\sigma=\im j_\sigma.
\end{equation}

Note that since a ray $\sigma$ admits no nontrivial subdivision, the
restriction of $\cF$ to $[\sigma]$ is the indecomposable sheaf
$\cL_{[\sigma]}$. Thus no additional summand indexed by $\sigma$
occurs in \eqref{eq4}, so $W_\sigma=0$ and hence $j_\sigma=0$
by \eqref{eq6}. In other words, only the zero cone and cones of dimension
at least two can index nonzero summands in the decomposition
\eqref{eq4}, see \cite[Theorem~2.5]{BBFK}.

\subsection{The local intersection pairing}
Fix $\sigma\in\Sigma$ and let $d=d_\sigma$. Following 
\cite[Section~3.8 and Lemma~4.15]{KaruRel}, we choose a volume
form on $V/\Span(\sigma)$. Together with the fixed volume form
on $V$, this specifies a volume form on $\Span(\sigma)$, which
we use for the relative intersection pairing on $\widehat\sigma$.

By \eqref{eq6}, the multiplicity space $W_\sigma$ is the image
of $j_\sigma$. Relative Poincar\'e duality on $\widehat\sigma$
induces a nondegenerate symmetric pairing on $W_\sigma$
\cite[Lemmas~4.15 and~4.16]{KaruRel}, defined by
\begin{equation}\label{eq7}
 \begin{aligned}
 B_\sigma\colon W_\sigma^k\times W_\sigma^{2d-k}&\longrightarrow\R,\\
 (j_\sigma a,j_\sigma b)&\longmapsto
 \langle a,j_\sigma b\rangle_{\widehat\sigma}
 =\langle b,j_\sigma a\rangle_{\widehat\sigma},
 \end{aligned}
\end{equation}
where $a\in\IH^k(\widehat\sigma,\partial\widehat\sigma)$ and
$b\in\IH^{2d-k}(\widehat\sigma,\partial\widehat\sigma)$.
The equality follows from the symmetry of the induced pairing
on relative intersection cohomology and shows that the value
depends only on $j_\sigma a$ and $j_\sigma b$.

By duality, $\dim_\R W_\sigma^{2j}=\dim_\R W_\sigma^{2(d-j)}$.
Since $W_\sigma$ vanishes in negative degrees, we have
\begin{equation}\label{eq8}
 \lambda_{\pi,\sigma}(t)=
 \sum_{j=0}^{d}\dim_\R W_\sigma^{2j}\,t^j
 =t^d\lambda_{\pi,\sigma}(t^{-1}).
\end{equation}
For the zero cone, $j_0$ is the identity on $\R$, so
$W_0=\R$, $B_0(1,1)=1$ by our normalization, and
$\lambda_{\pi,0}(t)=1$.

If $d$ is odd, then $\lambda_{\pi,\sigma}(-1)=0$ by
\eqref{eq8}, while $W_\sigma^d=0$ since $W_\sigma$ is
concentrated in even degrees. Thus
\[
 \sgn(W_\sigma^d,B_\sigma)=0=\lambda_{\pi,\sigma}(-1),
\]
which proves Theorem~\ref{thm2} for cones of odd dimension.

\subsection{The two subdivision formulas}\label{sec:filtration}

Suppose that $\Sigma$ is complete, so that $\widehat\Sigma$
and all the quotient stars $\Sigma_\sigma$ are complete as well.
Since $\cF(\Sigma)=\cL_{\widehat\Sigma}(\widehat\Sigma)$,
taking global sections in \eqref{eq4} and reducing modulo
$A^{>0}$, yields by \eqref{eq3} the decomposition
\begin{equation}\label{eq9}
 \IH^k(\widehat\Sigma)\simeq
 \bigoplus_{\sigma\in\Sigma}\bigoplus_{i\in\Z}
 W_\sigma^i\otimes_\R\IH^{k-i}(\Sigma_\sigma).
\end{equation}
Since $\Sigma_0=\Sigma$ and $W_0=\R$ in degree zero, the
summand corresponding to the zero cone is $\IH^k(\Sigma)$.
The remaining summands account for the change in intersection
cohomology under subdivision.

We use this decomposition to compare the $h$-polynomials and
the signatures of $\widehat\Sigma$ and $\Sigma$.

\begin{proposition}\label{prop1}
Let $\pi\colon\widehat\Sigma\to\Sigma$ be a subdivision of a
complete fan $\Sigma$. Then
\begin{align}
 h_{\widehat\Sigma}(t)&=\sum_{\sigma\in\Sigma}
          \lambda_{\pi,\sigma}(t)h_{\Sigma_\sigma}(t),\label{eq10}\\
 \sgn(\widehat\Sigma)&=\sum_{\sigma\in\Sigma}
          \sgn(W_\sigma^{d_\sigma},B_\sigma)\,
          \sgn(\Sigma_\sigma).\label{eq11}
\end{align}
Moreover, the terms corresponding to the zero cone
in \eqref{eq10} and \eqref{eq11} are $h_\Sigma(t)$ and
$\sgn(\Sigma)$, respectively.
\end{proposition}

\begin{proof}[Proof of \eqref{eq10}]
In \eqref{eq9}, the summand
$W_\sigma^{2j}\otimes_\R\IH^{2q}(\Sigma_\sigma)$ occurs in
degree $2(j+q)$. Its dimension therefore enters the coefficient
of $t^{j+q}$ in $h_{\widehat\Sigma}(t)$. For each $\sigma$,
summing over $j$ and $q$ amounts to multiplying the two polynomials
\[
 \left(\sum_{j\ge0}\dim_\R W_\sigma^{2j}\,t^j\right)
 \left(\sum_{q\ge0}b_q(\Sigma_\sigma)t^q\right)
 =\lambda_{\pi,\sigma}(t)h_{\Sigma_\sigma}(t).
\]
Summing over $\sigma$ proves \eqref{eq10}.
\end{proof}

The proof of \eqref{eq11} requires some care, since the
decomposition \eqref{eq9} in degree $n$ may fail to be
orthogonal with respect to the middle intersection pairing
$B_{\widehat\Sigma}$. In the companion paper \cite{MW}, the first author
computes the signature of a toric resolution by passing from the
direct image of the intersection complex to its zeroth perverse
cohomology sheaf. The linear algebra underlying this
reduction has a natural counterpart for fans, by means of
Karu's perverse filtration \cite[Section~4]{KaruRel} on the middle intersection cohomology group
$H=\IH^n(\widehat\Sigma)$. Specifically,  we will show that the intersection
pairing on $H$ has the same signature as the induced pairing on
the graded quotient of perverse degree zero.

We first describe Karu's perverse filtration on the direct image
sheaf $\cF=\pi_*\cL_{\widehat\Sigma}$, after shifting its grading
by $n$. We use Karu's convention $M(s)^k=M^{k+s}$ for grading
shifts.
For a fixed decomposition \eqref{eq4}, a homogeneous basis vector
of degree $i$ in $W_\sigma$ corresponds to a copy of
$\cL^\sigma(-i)$ in $\cF$, hence to a copy of
$\cL^\sigma(n-i)$ in $\cF(n)$.
In Karu's terminology \cite[Section~4.1]{KaruRel}, the sheaf
$\cL^\sigma(n-d_\sigma)$ has perverse degree zero, and
$\cL^\sigma(n-d_\sigma-a)$ has perverse degree $a$.
Since $n-i=(n-d_\sigma)-(i-d_\sigma)$, 
the perverse degree of the above copy is $a=i-d_\sigma$.

For each $p\in\Z$, let $\tau_{\le p}(\cF(n))$ be the subsheaf
of $\cF(n)$ consisting of the direct sum of all copies of
perverse degree at most $p$. Thus
\[
 \tau_{\le p}(\mathcal F(n))=
 \bigoplus_{\substack{\sigma\in\Sigma,\ i\in\mathbb Z\\
                       i-d_\sigma\le p}}
 \bigl(W_\sigma^i\otimes_{\mathbb R}\mathcal L^\sigma\bigr)(n).
\]
These subsheaves form the perverse filtration of $\cF(n)$.

We now pass to the middle intersection cohomology group
$H=\IH^n(\widehat\Sigma)$. The shift by $n$ places this group
in degree zero of the reduced global sections of $\cF(n)$.
Taking global sections of the above filtration, reducing
modulo $A^{>0}$ and taking the degree-zero part, we obtain
the induced filtration on $H$,
\[
 P_pH=
 \bigl(\overline{\Gamma(\Sigma,\tau_{\le p}(\cF(n)))}\bigr)^0
 \subseteq
 \bigl(\overline{\Gamma(\Sigma,\cF(n))}\bigr)^0
 =H.
\]
Here the inclusion follows from the fact that each
$\tau_{\le p}(\cF(n))$ is a direct summand of $\cF(n)$
under the chosen decomposition.

By \eqref{eq9}, the summands of $H$ of perverse degree $a$
form the subspace
\[
 H_a=\bigoplus_{\sigma\in\Sigma}
 W_\sigma^{d_\sigma+a}\otimes_\R
 \IH^{n-d_\sigma-a}(\Sigma_\sigma).
\]
In particular,
\[
 H=\bigoplus_{a\in\Z}H_a,\quad
 P_pH=\bigoplus_{a\le p}H_a,\quad
 \Gr_p^P H:=P_pH/P_{p-1}H\simeq H_p.
\]
The subspaces $H_a$ may depend on the choice of the
decomposition \eqref{eq4}, but the perverse filtration
$P$ is independent of this choice, as the next lemma shows.

\begin{lemma}\label{lem1}
The filtration $P$ is independent of the choice of the
decomposition \eqref{eq4}. For every $p\in\Z$, we have
\[
 (P_pH)^\perp=P_{-p-1}H
\]
with respect to $B_{\widehat\Sigma}$.
The induced perfect pairing between $\Gr_p^P H$ and
$\Gr_{-p}^P H$ vanishes between summands indexed by distinct
cones. For each $\sigma\in\Sigma$, the pairing between
\[
 W_\sigma^{d_\sigma+p}\otimes_\R\IH^{n-d_\sigma-p}(\Sigma_\sigma)
 \quad\text{and}\quad
 W_\sigma^{d_\sigma-p}\otimes_\R\IH^{n-d_\sigma+p}(\Sigma_\sigma)
\]
is the tensor product of the two intersection pairings,
\[
 (u\otimes x,v\otimes y)\longmapsto
 B_\sigma(u,v)B_{\Sigma_\sigma}(x,y).
\]
\end{lemma}

\begin{proof}
By \cite[Corollary~4.2]{KaruRel}, the perverse filtration
of $\cF(n)$ is independent of the decomposition \eqref{eq4}.
Since $P_pH$ is obtained from its $p$-th term by taking global
sections, reducing modulo $A^{>0}$ and taking the degree-zero
part, the same holds for $P_pH$.

By \cite[Theorem~3.7]{KaruRel}, the self-duality of
$\cL_{\widehat\Sigma}(n)$ induces a self-duality of $\cF(n)$.
The key observation in \cite[Lemma~4.14]{KaruRel} is that two
summands of perverse degrees $a$ and $b$ can pair nontrivially
only if $a+b\ge0$. In fact, the pairing corresponds to a morphism from the first
summand to the dual of the second, which has perverse degree
$-b$ by \cite[Lemma~4.13]{KaruRel}. Since morphisms preserve
the perverse filtration \cite[Proposition~4.1]{KaruRel},
such a morphism is zero unless $-b\le a$.
Since the above self-duality induces $B_{\widehat\Sigma}$
on reduced global sections in degree zero, we have
\[
 B_{\widehat\Sigma}(H_a,H_b)=0\quad\text{if } \ a+b<0.
\]
By the definition of the perverse filtration, it follows that
\[
 B_{\widehat\Sigma}(P_pH,P_{-p-1}H)=0.
\]

Moreover, duality in complementary degrees on $W_\sigma$
and $\IH^\bullet(\Sigma_\sigma)$ implies that
$\dim H_a=\dim H_{-a}$. Hence
\[
 \dim(P_pH)^\perp=\sum_{a>p}\dim H_a
 =\sum_{a\le -p-1}\dim H_a=\dim P_{-p-1}H.
\]
Thus $(P_pH)^\perp=P_{-p-1}H$ and, replacing $p$ by $-p$,
we also have $(P_{-p}H)^\perp=P_{p-1}H$. Hence the elements
of $P_pH$ pairing trivially with all of $P_{-p}H$ form the
subspace $P_{p-1}H$, and similarly with $p$ and $-p$
interchanged. Passing to the respective quotients, we obtain
a perfect pairing
\[
 \Gr_p^P H\times\Gr_{-p}^P H\longrightarrow\R.
\]

By Karu's description of the intersection pairing on the
graded quotients \cite[Lemma~4.4 and Section~4.4]{KaruRel},
summands corresponding to distinct cones are orthogonal.
For each cone $\sigma$, the pairing is the tensor product
of the pairing on the multiplicity spaces with the standard
pairing on the reduced global sections of $\cL^\sigma$.
The former is $B_\sigma$ by
\cite[Lemmas~4.15--4.16]{KaruRel} and \eqref{eq7}, whereas
the latter coincides under \eqref{eq3} with $B_{\Sigma_\sigma}$
by \cite[Section~3.8]{KaruRel}.
\end{proof}

\begin{proof}[Proof of \eqref{eq11}]
We first show that passing to the graded quotient of perverse
degree zero preserves the signature of the intersection pairing.

Let $N=P_{-1}H$. By Lemma~\ref{lem1},
\[
 N\subseteq N^\perp=P_0H,\quad N^\perp/N=\Gr_0^P H.
\]
Choose a complement $C$ of $N$ in $N^\perp$, i.e.,
$N^\perp=N\oplus C$. The quotient map restricts to an
isomorphism
\[
 C\overset{\sim}{\longrightarrow}N^\perp/N=\Gr_0^P H
\]
which identifies the restriction of $B_{\widehat\Sigma}$
to $C$ with the induced intersection pairing on $\Gr_0^P H$.
Since the latter is nondegenerate by Lemma~\ref{lem1},
we have $C\cap C^\perp=0$. Moreover, since $B_{\widehat\Sigma}$
is nondegenerate on $H$, we have
$\dim C+\dim C^\perp=\dim H$. Hence $H=C\oplus C^\perp$
orthogonally.

If $r=\dim N$, then $\dim N^\perp=\dim H-r$ and
$\dim C=\dim H-2r$. Thus $C^\perp$ has dimension $2r$ and,
since $C\subseteq N^\perp$, contains the $r$-dimensional
subspace $N$ on which the intersection pairing vanishes
identically. Choose an orthogonal decomposition $C^\perp=C_+\oplus C_-$
such that $B_{\widehat\Sigma}$ is positive definite on $C_+$
and negative definite on $C_-$. Since
$B_{\widehat\Sigma}(x,x)=0$ for every $x\in N$, we have
\[
 N\cap C_+=N\cap C_-=0.
\]
These intersections are the kernels of the projections
$N\to C_-$ and $N\to C_+$, respectively, so both projections
are injective. Both subspaces
therefore have dimension at least $r$, hence exactly $r$,
so $\sgn(C^\perp)=0$. We conclude that
\[
 \sgn(\widehat\Sigma)=\sgn(C)=\sgn(\Gr_0^P H).
\]

By Lemma~\ref{lem1} with $p=0$, the induced intersection
pairing on $\Gr_0^P H$ is the orthogonal direct sum
\[
 \bigoplus_{\sigma\in\Sigma}^{\perp}
 (W_\sigma^{d_\sigma},B_\sigma)\otimes_\R
 \bigl(\IH^{n-d_\sigma}(\Sigma_\sigma),B_{\Sigma_\sigma}\bigr).
\]
Since signatures are additive under orthogonal direct sums
and multiplicative under tensor products, \eqref{eq11} follows.
\end{proof}

\section{From projective fans to complete fans}\label{sec:global}

\subsection{Projectivity of a subdivision}

In the proof of Theorem~\ref{thm1} we use the projectivity of
the fan $\widehat\Sigma$ to compute $\sgn(\widehat\Sigma)$
and the projectivity of the subdivision
$\pi\colon\widehat\Sigma\to\Sigma$ to apply Karu's relative
Hodge--Riemann relations \cite[Theorem~1.2]{KaruRel}
to the multiplicity spaces $W_\sigma$.

Let $\pi\colon\widehat\Sigma\to\Sigma$ be a subdivision of a
fan $\Sigma$, not necessarily complete. Recall that
$\widehat\sigma$ is the subfan of $\widehat\Sigma$ consisting
of all cones contained in $\sigma$.
Following \cite{KaruRel},
a conewise linear function $\widehat\ell$ on $\widehat\Sigma$
is called strictly convex relative to $\pi$ if its restriction
to each $\sigma\in\Sigma$ is strictly convex on $\widehat\sigma$. Here strict convexity means that for every maximal cone
$\gamma$ of $\widehat\sigma$ there is a linear function
$\ell_\gamma$ on $\Span(\sigma)$ such that
$\widehat\ell=\ell_\gamma$ on $\gamma$ and
$\widehat\ell>\ell_\gamma$ on $\sigma\setminus\gamma$. 
The subdivision $\pi$ is called projective if such a function
exists.

If $\widehat\Sigma$ is a projective fan, any strictly convex
function $\widehat\ell$ on $\widehat\Sigma$ is strictly convex
relative to $\pi$. To see this, fix $\sigma\in\Sigma$ and let
$\gamma$ be a maximal cone of $\widehat\sigma$. Choose a maximal
cone $\widehat\tau$ of $\widehat\Sigma$ containing $\gamma$.
Since $\pi$ is a subdivision, there exists $\tau\in\Sigma$
with $\widehat\tau\subseteq\tau$. 
As $\tau\cap\sigma\preceq\tau$, we have
$\gamma\subseteq\widehat\tau\cap\sigma
 =\widehat\tau\cap(\tau\cap\sigma)\preceq\widehat\tau$. 
Since $\widehat\tau\cap\sigma$ is a face of $\widehat\tau$
contained in $\sigma$, it is a cone of the subfan
$\widehat\sigma$. As $\gamma$ is a maximal cone of
$\widehat\sigma$, the inclusion
$\gamma\subseteq\widehat\tau\cap\sigma$ must be an equality.
By strict convexity of $\widehat\ell$ on $\widehat\Sigma$, there exists a linear function
$\ell_{\widehat\tau}$ on $V$ such that
$\widehat\ell(x)\ge\ell_{\widehat\tau}(x)$ for all $x\in V$, 
with equality if and only if $x\in\widehat\tau$.
Restricting this inequality to $\sigma$, we see that equality
holds exactly on $\widehat\tau\cap\sigma=\gamma$.
Since $\gamma$ was an arbitrary maximal cone of
$\widehat\sigma$, this shows that $\widehat\ell|_\sigma$
is strictly convex on $\widehat\sigma$.

Following \cite{KaruRel},
we consider the action of $\widehat\ell$ on $W_\sigma$.
Multiplication by $\widehat\ell$ preserves sections vanishing
on $\partial\widehat\sigma$ and commutes with $j_\sigma$.
Since $W_\sigma=\im j_\sigma$ by \eqref{eq6}, it induces
the degree-two endomorphism
\begin{equation}
\label{eqL}
 L\colon W_\sigma^i\longrightarrow W_\sigma^{i+2},\quad
 L(j_\sigma a)=j_\sigma(\widehat\ell a).
\end{equation}
For $a,b\in\IH^\bullet(\widehat\sigma,\partial\widehat\sigma)$
with $\deg a+\deg b=2d_\sigma-2$, we have
\[
\begin{aligned}
 B_\sigma(Lj_\sigma a,j_\sigma b)
 &=B_\sigma(j_\sigma(\widehat\ell a),j_\sigma b)
 &&\text{by definition of }L\\
 &=\langle\widehat\ell a,j_\sigma b\rangle_{\widehat\sigma}
 &&\text{by }\eqref{eq7}\\
 &=\langle a,\widehat\ell(j_\sigma b)\rangle_{\widehat\sigma}
 &&\text{by \cite[Section~3.8]{KaruRel}}\\
 &=\langle a,j_\sigma(\widehat\ell b)\rangle_{\widehat\sigma}
 &&\text{since }\widehat\ell j_\sigma=j_\sigma\widehat\ell\\
 &=B_\sigma(j_\sigma a,j_\sigma(\widehat\ell b))
 &&\text{by }\eqref{eq7}\\
 &=B_\sigma(j_\sigma a,Lj_\sigma b)
 &&\text{by definition of }L.
\end{aligned}
\]
Here the third equality follows from the compatibility of
the relative intersection pairing with multiplication by
conewise polynomial functions. Since $W_\sigma=\im j_\sigma$,
we conclude that $L$ is self-adjoint with respect to $B_\sigma$.
Its action on $W_\sigma$ depends only on the restriction
of $\widehat\ell$ to $\sigma$.


\subsection{The signature of a Lefschetz pairing}
The following lemma is a standard consequence of the Lefschetz
decomposition and the Hodge--Riemann relations
(cf.~\cite[Lemma~2.4]{KaruHL}). We include the proof in the
generality needed for our applications to the intersection
cohomology of projective fans and to the multiplicity spaces
of projective subdivisions.

\begin{lemma}\label{lem2}
Let $E=\bigoplus_{i=0}^d E^{2i}$ be a finite-dimensional graded
real vector space concentrated in even degrees, and let $B$
be a symmetric bilinear pairing on $E$ pairing complementary
degrees $k$ and $2d-k$ perfectly and vanishing on all other
pairs of degrees. Suppose that a linear operator $L$ of degree
two is self-adjoint for $B$ and satisfies Hard Lefschetz, i.e., 
\[
 L^r\colon E^{d-r}\overset{\sim}{\longrightarrow} E^{d+r}
 \quad\text{for } \ 0\le r\le d .
\]
For $0\le 2j\le d$ define the primitive subspace
\[
 P^{2j}=\ker\bigl(L^{d-2j+1}\colon E^{2j}\to E^{2d-2j+2}\bigr),
\]
where $E^i=0$ for $i<0$ or $i>2d$. Assume the Hodge--Riemann
relations hold, i.e., 
\[
 (-1)^j B(x,L^{d-2j}x)>0
 \quad\text{for every nonzero }x\in P^{2j}.
\]
Let $e_i=\dim_\R E^{2i}$ and $e_{-1}=0$. For $0\le 2k\le d$,
the bilinear pairing
\[
 Q_k\colon E^{2k}\times E^{2k}\longrightarrow\R,\quad
 Q_k(x,y)=B(x,L^{d-2k}y)
\]
is symmetric and nondegenerate. Moreover, in any basis of $E^{2k}$
in which the matrix of $Q_k$ is diagonal with entries $\pm1$,
the numbers of $+1$'s and $-1$'s on the diagonal are,
respectively,
\begin{equation}\label{eq12}
 \sum_{\substack{0\le j\le k\\ j\ \mathrm{even}}}(e_j-e_{j-1}),
 \quad
 \sum_{\substack{0\le j\le k\\ j\ \mathrm{odd}}}(e_j-e_{j-1}).
\end{equation}
In particular, the signature of the middle pairing is
\begin{equation}\label{eq13}
 \sgn(E^d,B)=\sum_{j=0}^d(-1)^j e_j.
\end{equation}
\end{lemma}

\begin{proof}
Since $L$ is self-adjoint and $B$ is symmetric, we have
\[
 Q_k(x,y)=B(x,L^{d-2k}y)
 =B(L^{d-2k}x,y)
 =B(y,L^{d-2k}x)
 =Q_k(y,x).
\]
Moreover, $Q_k$ is nondegenerate since $B$ pairs $E^{2k}$
and $E^{2d-2k}$ perfectly and
$L^{d-2k}\colon E^{2k}\to E^{2d-2k}$ is an isomorphism
by Hard Lefschetz.

To prove \eqref{eq12}, we compare $Q_k$ on $E^{2k}$ with
$Q_{k-1}$ on $E^{2k-2}$. For $k=0$ we have $P^0=E^0$,
so $Q_0$ is positive definite by the Hodge--Riemann relations.
For $1\le k\le d/2$, Hard Lefschetz implies that
$L^{d-2k+2}\colon E^{2k-2}\to E^{2d-2k+2}$ is an isomorphism,
so $L$ is injective on $E^{2k-2}$. Since $L$ is self-adjoint, we have
\[
 Q_k(Lx,Ly)=B(Lx,L^{d-2k+1}y)
 =B(x,L^{d-2k+2}y)=Q_{k-1}(x,y),
 \quad x,y\in E^{2k-2}.
\]
Thus the restriction of $Q_k$ to $LE^{2k-2}$ is nondegenerate.
A vector $z\in E^{2k}$ is orthogonal to this image if and only if
\[
 0=Q_k(z,Ly)=B(z,L^{d-2k+1}y)=B(L^{d-2k+1}z,y)
 \quad\text{for all }y\in E^{2k-2}.
\]
Since $B$ pairs $E^{2d-2k+2}$ and $E^{2k-2}$ perfectly,
this is equivalent to $L^{d-2k+1}z=0$, i.e.,
$z\in P^{2k}$. We therefore
have the $Q_k$-orthogonal decomposition
\[
 E^{2k}=LE^{2k-2}\oplus P^{2k},\quad
 \dim_\R P^{2k}=e_k-e_{k-1}.
\]
By the Hodge--Riemann relations, the restriction of $Q_k$
to $P^{2k}$ is positive definite if $k$ is even and negative
definite if $k$ is odd. Hence, in passing from $Q_{k-1}$ to
$Q_k$, we add $e_k-e_{k-1}$ diagonal entries equal to
$(-1)^k$. This proves \eqref{eq12} by induction.

If $d=2m$, then $Q_m$ is $B$ on $E^d$, so its signature is the
difference of the two numbers in \eqref{eq12}, that is,
\[
 \sgn(E^d,B)=\sum_{j=0}^m(-1)^j(e_j-e_{j-1}).
 \]
Reindexing the terms involving $e_{j-1}$ and using $e_{-1}=0$, we get
\[
 \sgn(E^d,B)=\sum_{j=0}^m(-1)^j e_j
   +\sum_{j=0}^{m-1}(-1)^j e_j=2\sum_{j=0}^{m-1}(-1)^j e_j+(-1)^m e_m.
\]
Since $B$ pairs $E^{2j}$ and $E^{2(d-j)}$ perfectly, we have
$e_j=e_{d-j}$. Moreover, $(-1)^j=(-1)^{d-j}$ since $d=2m$.
Hence
\[
 \sum_{j=0}^{m-1}(-1)^j e_j
 =\sum_{j=0}^{m-1}(-1)^{d-j}e_{d-j}
 =\sum_{j=m+1}^{d}(-1)^j e_j.
\]
It follows that
\[
 \sgn(E^d,B)=\sum_{j=0}^{d}(-1)^j e_j.
\]

If $d$ is odd, the signature of $B$ on $E^d$ is zero since
$E^d=0$. The alternating sum in \eqref{eq13} also vanishes,
since the terms for $j$ and $d-j$ cancel in pairs.
\end{proof}

\begin{remark}\label{rem:wood}
For projective fans, Theorem~\ref{thm1} already appears in the second author's paper 
\cite{Wood}. We recover this result here 
by applying Lemma~\ref{lem2} to $E=\IH^\bullet(\Sigma)$,
with $d=n$, $B=B_\Sigma$ and $L$ acting by multiplication
by a strictly convex conewise linear function on $\Sigma$.
The remaining hypotheses of Lemma~\ref{lem2} follow from
the Hard Lefschetz theorem \cite{KaruHL} and the
Hodge--Riemann relations \cite{BLHR}
(see also \cite[Theorems~2.2 and~3.8]{KaruRel}). 
It follows from \eqref{eq13} that
\[
 \sgn(\Sigma)=\sum_{j=0}^n(-1)^j
 \dim_\R\IH^{2j}(\Sigma)=h_\Sigma(-1).
\]
\end{remark}

We next apply the same argument to the local intersection
pairing $B_\sigma$ on $W_\sigma$. 
Here the dimension of the cone replaces the dimension of the fan.

\begin{proposition}\label{prop2}
Let $\pi\colon\widehat\Sigma\to\Sigma$ be a projective subdivision.
Then \eqref{eq2} holds for every $\sigma\in\Sigma$. If $\Sigma$
is complete, then
\begin{equation}\label{eq14}
 \sgn(\widehat\Sigma)=\sgn(\Sigma)+
 \sum_{0\ne\sigma\in\Sigma}\lambda_{\pi,\sigma}(-1)\sgn(\Sigma_\sigma).
\end{equation}
\end{proposition}

\begin{proof}
Fix $\sigma\in\Sigma$ and let $d=d_\sigma$. Choose
$\widehat\ell$ strictly convex relative to $\pi$, and let $L$
be its action on $W_\sigma$ as in \eqref{eqL}.
We apply Lemma~\ref{lem2} for
$E=W_\sigma$ and $B=B_\sigma$. Recall that $W_\sigma$ is
concentrated in even degrees between $0$ and $2d$, that
$B_\sigma$ is a symmetric pairing which pairs complementary
degrees perfectly, and that $L$ is self-adjoint with respect
to $B_\sigma$.

By the relative Hard Lefschetz theorem and relative
Hodge--Riemann relations \cite[Theorems~1.1, 1.2 and 1.3]{KaruRel},
for each $0\le r\le d$ we have
\[
 L^r\colon W_\sigma^{d-r}\overset{\sim}{\longrightarrow} W_\sigma^{d+r},
\]
and, for every nonzero $x\in W_\sigma^{d-r}$ with $L^{r+1}x=0$,
\[
 (-1)^{(d-r)/2}B_\sigma(x,L^rx)>0.
\]
Taking $r=d-2j$, the condition $L^{r+1}x=0$ means that
$x$ belongs to the primitive subspace $P^{2j}$ of
Lemma~\ref{lem2}, and the last inequality becomes
\[
 (-1)^j B_\sigma(x,L^{d-2j}x)>0.
\]
Thus all hypotheses of Lemma~\ref{lem2} are satisfied.
Applying \eqref{eq13} with $e_j=\dim_\R W_\sigma^{2j}$ yields that
\[
 \sgn(W_\sigma^d,B_\sigma)
 =\sum_{j=0}^d(-1)^j\dim_\R W_\sigma^{2j}
 =\lambda_{\pi,\sigma}(-1),
\]
where the last equality follows from \eqref{eq8}.
This proves \eqref{eq2}.

For complete $\Sigma$ we substitute this identity into
\eqref{eq11}. The term at the zero cone is $\sgn(\Sigma)$,
since $B_0(1,1)=1$ and $\Sigma_0=\Sigma$. This proves \eqref{eq14}.
\end{proof}


\subsection{A refinement by a projective fan}

The following lemma plays the same role in the proof of
Theorem~\ref{thm1} as the toric Chow lemma does in the geometric setting of 
\cite{MW}. For a proof, e.g., see \cite[Chapter~V, Theorems~4.4 and~4.5]{Ewald}.

\begin{lemma}\label{lem3}
Every complete fan $\Sigma$ admits a subdivision
$\pi\colon\widehat\Sigma\to\Sigma$ with $\widehat\Sigma$
projective.
\end{lemma}

Since the projectivity of $\widehat\Sigma$ implies that
of $\pi$, we can now apply the projective case of
Theorem~\ref{thm1} to $\widehat\Sigma$ and
Proposition~\ref{prop2} to $\pi$ to prove Theorem~\ref{thm1} for any complete fan $\Sigma$.

\begin{proof}[Proof of Theorem~\ref{thm1}]
For $n=0$, we have $V=\{0\}$, so $\Sigma$ consists only
of the zero cone, with associated toric variety $X_\Sigma$
consisting of a point. Hence
\[
 \sgn(\Sigma)=h_\Sigma(-1)=\dim_\R\IH^0(\Sigma)
 =\dim_\R\IH^0(X_\Sigma)=1.
\] 
Assume the assertion holds in all
dimensions less than $n$, and choose the subdivision of
Lemma~\ref{lem3}. Since $\widehat\Sigma$ is projective,
$\sgn(\widehat\Sigma)=h_{\widehat\Sigma}(-1)$, and since
$\pi$ is projective, \eqref{eq14} applies.
For $\sigma\ne0$ the complete fan $\Sigma_\sigma$ has dimension
$n-d_\sigma<n$, so the induction hypothesis applies. We obtain
\[
 \begin{aligned}
 \sgn(\Sigma)
 &=\sgn(\widehat\Sigma)-
      \sum_{\sigma\ne0}\lambda_{\pi,\sigma}(-1)\sgn(\Sigma_\sigma)\\
 &=h_{\widehat\Sigma}(-1)-
      \sum_{\sigma\ne0}\lambda_{\pi,\sigma}(-1)h_{\Sigma_\sigma}(-1)\\
 &=h_\Sigma(-1)
 \end{aligned}
\]
by \eqref{eq10} and $\lambda_{\pi,0}=1$.
\end{proof}


We can now prove Theorem~\ref{thm2}.

\begin{proof}[Proof of Theorem~\ref{thm2}]
We argue by induction on the dimension $d$ of the cone
$\sigma\in\Sigma$. In view of the discussion following
\eqref{eq8}, we may assume that $d>0$ is even.

Suppose for the moment that the subdivision
$\widehat\sigma\to[\sigma]$ extends to a subdivision
$\widetilde\pi\colon\widehat\Phi\to\Phi$ of a complete
fan $\Phi$ in $\Span(\sigma)$. Since $\pi$ and
$\widetilde\pi$ agree over $[\sigma]$, we obtain the same
$W_\sigma$ and $B_\sigma$ from \eqref{eq6} and \eqref{eq7}
for both subdivisions, provided we use the same volume
form on $\Span(\sigma)$.

Applying Theorem~\ref{thm1} to $\widehat\Phi$ and the
quotient stars $\Phi_\tau$, we obtain from \eqref{eq10} 
and \eqref{eq11} that
\[
 \sgn(\widehat\Phi)
 =\sum_{\tau\in\Phi}
 \lambda_{\widetilde\pi,\tau}(-1)\sgn(\Phi_\tau)
 =\sum_{\tau\in\Phi}
 \sgn(W_\tau^{d_\tau},B_\tau)\sgn(\Phi_\tau).
\]
By the induction hypothesis, the terms corresponding to
cones $\tau\in\Phi$ of dimension smaller than $d$ agree
in the two sums. For every $d$-dimensional cone $\tau$
of $\Phi$, the quotient star $\Phi_\tau$ consists of
the zero cone in $\Span(\sigma)/\Span(\tau)=\{0\}$,
so that $\sgn(\Phi_\tau)=1$. Hence
\[
 \sum_{\substack{\tau\in\Phi\\ \dim\tau=d}}
 \lambda_{\widetilde\pi,\tau}(-1)
 =
 \sum_{\substack{\tau\in\Phi\\ \dim\tau=d}}
 \sgn(W_\tau^d,B_\tau).
\]
It remains to construct an extension for which
$W_\tau=0$ for every $d$-dimensional cone $\tau$ of
$\Phi$ other than $\sigma$.

Choose $v\in\operatorname{relint}\sigma$ and let
$\rho=\R_{\geq 0}(-v)$. Following \cite[Section~5.1]{KaruRel},
we extend the subdivision $\widehat\sigma\to[\sigma]$ to a
subdivision $\widetilde\pi\colon\widehat\Phi\to\Phi$ of
complete fans in $\Span(\sigma)$ by setting
\[
 \Phi=[\sigma]\cup\{\rho+\tau\mid \tau\in\partial\sigma\},\quad
 \widehat\Phi=\widehat\sigma\cup
 \{\rho+\gamma\mid \gamma\in\partial\widehat\sigma\}.
\]
Since $v\notin\Span(\tau)$ for every proper face $\tau$
of $\sigma$, the cone $\rho+\tau$ spanned by $\rho$ and
$\tau$ has dimension $1+\dim\tau$.
In particular, the $d$-dimensional cones of $\Phi$ other
than $\sigma$ are  the cones $\rho+F$, with $F$
a facet of $\sigma$.
Let us describe the subdivision of such a cone $\rho+F$.
Since $\Span(\sigma)=\R v\oplus\Span(F)$, addition induces
an isomorphism of cones
\[
 \rho\times F\overset{\sim}{\longrightarrow} \rho+F,\quad
 (x,y)\longmapsto x+y.
\]
Moreover, $(\rho+F)\cap\sigma=F$, since $\rho$ and
$\sigma$ lie on opposite sides of the supporting
hyperplane $\Span(F)$. Let $\widehat F$ denote the
subfan of $\widehat\sigma$ consisting of all cones
contained in $F$. It follows from the construction
of $\widehat\Phi$ that its cones contained in $\rho+F$
are
\[
 \gamma\quad\text{and}\quad\rho+\gamma,
 \quad\text{with }\gamma\in\widehat F.
\]
Under the above isomorphism, these correspond to the
cones $\{0\}\times\gamma$ and $\rho\times\gamma$,
respectively, of the product fan $[\rho]\times\widehat F$.
Thus the subdivision of $\rho+F$ is the product of the
identity on $[\rho]$ with the subdivision $\widehat F\to[F]$.
In particular, we have
\[
 \begin{aligned}
 \widehat{\rho+F}&\simeq[\rho]\times\widehat F,\\
\partial\bigl(\widehat{\rho+F}\bigr)
 &\simeq(\partial\rho\times\widehat F)
 \cup([\rho]\times\partial\widehat F).
 \end{aligned}
\]
By the absolute and relative K\"unneth formulas
\cite[Lemmas~10.1 and 10.2]{BLHR}, we obtain
\[
 \begin{aligned}
 \IH^\bullet(\widehat{\rho+F},\partial\bigl(\widehat{\rho+F}\bigr))
 &\simeq\IH^\bullet([\rho],\partial\rho)
 \otimes_\R\IH^\bullet(\widehat F,\partial\widehat F),\\
 \IH^\bullet(\widehat{\rho+F})
 &\simeq\IH^\bullet([\rho])
 \otimes_\R\IH^\bullet(\widehat F).
 \end{aligned}
\]
Under these identifications, the map $j_{\rho+F}$ from
relative to absolute intersection cohomology is given by
\[
 a\otimes b\longmapsto j_\rho(a)\otimes j_F(b),
\]
since the inclusion of sections vanishing on the boundary
into all sections is the tensor product of the corresponding
inclusions on the two factors. As $j_\rho=0$ by the
calculation following \eqref{eq6}, we conclude that
\[
 W_{\rho+F}=\operatorname{im}j_{\rho+F}=0.
\]

The equality of the two sums over $d$-dimensional cones
therefore reduces to
\[
 \lambda_{\pi,\sigma}(-1)
 =\lambda_{\widetilde\pi,\sigma}(-1)
 =\sgn(W_\sigma^d,B_\sigma).
 \qedhere
\]
\end{proof}


\subsection{Comparison with star subdivisions}

For complete simplicial fans, Bressler and Robayo Bargans
prove Theorem~\ref{thm1} by studying the change in signature
and in the value of the $h$-polynomial at $-1$ under star
subdivisions \cite[Section~6]{BRB}. We now explain how their
formulas follow from our subdivision formulas.

Let $\Sigma$ be a complete simplicial fan of dimension $n$,
and let $\pi\colon\widehat\Sigma\to\Sigma$ be the star
subdivision at a cone $\tau\in\Sigma$ of dimension $r\ge2$,
obtained by inserting a ray through a point of
$\operatorname{relint}\tau$. Since both fans are simplicial, we have
$\cL_\Sigma\simeq\cA_\Sigma$ and 
$\cL_{\widehat\Sigma}\simeq\cA_{\widehat\Sigma}$
by \cite[Lemma~4.6 and Proposition~5.2]{BL}.

Let $\cM$ be the restriction of $\cA_\Sigma$ to the cones
containing $\tau$, extended by zero to $\Sigma$.
By \cite[(6.1)]{BRB}, we have a decomposition
\[
 \pi_*\cA_{\widehat\Sigma}\simeq
 \cA_\Sigma\oplus
 \bigoplus_{j=1}^{r-1}\cM(-2j),
\]
where $\cM(-2j)^k=\cM^{k-2j}$.
We claim that $\cM\simeq\cL^\tau$. Indeed, by the above
decomposition, $\cM(-2)$ is a direct summand of the pure
sheaf $\pi_*\cA_{\widehat\Sigma}$. Hence $\cM$ is pure
and, in particular, flabby. Moreover, by definition,
\[
 \operatorname{supp}\cM
 =\{\sigma\in\Sigma:\tau\preceq\sigma\},
 \quad \cM_\tau=A_\tau.
\]
It remains to verify the minimal free cover condition.
Fix $\sigma\succ\tau$. Since $\cM_\gamma=0$ whenever
$\tau\not\preceq\gamma$, the restriction map takes the form
\[
\begin{aligned}
 A_\sigma=\cM([\sigma])&\longrightarrow\cM(\partial\sigma),\\
 f&\longmapsto(f|_\gamma)_{\tau\preceq\gamma\prec\sigma}.
\end{aligned}
\]
This map is surjective since $\cM$ is flabby. Moreover,
the image of $1$ is the nonzero section
$e=(1)_{\tau\preceq\gamma\prec\sigma}$
of degree zero. Since the image of any $f\in A_\sigma$
is $fe$, we have $\cM(\partial\sigma)=A_\sigma e$.
Thus reduction modulo $A_\sigma^{>0}$ yields an isomorphism
\[
 \overline{A_\sigma}=\R\overset{\sim}{\longrightarrow} 
 \overline{\cM(\partial\sigma)}=\R\bar e,\quad
 1\longmapsto\bar e.
\]
This proves the claim by the uniqueness of $\cL^\tau$.

Comparing the above decomposition of $\pi_*\cA_{\widehat\Sigma}$
with \eqref{eq4}, we see that the summand $\cA_\Sigma$
corresponds to the zero cone, while each summand $\cM(-2j)$
contributes one basis element of degree $2j$ to $W_\tau$.
Thus
\[
 W_\tau^i\simeq
 \begin{cases}
 \R & \text{if }i\in\{2,4,\ldots,2r-2\},\\
 0 & \text{otherwise},
 \end{cases}
 \] and
$W_\sigma=0$ for $\sigma\ne0,\tau$. 
It follows that
\begin{equation}\label{eq15}
 \lambda_{\pi,\tau}(t)=t+t^2+\cdots+t^{r-1}.
\end{equation}
Substituting into \eqref{eq10}, we obtain
\[
 h_{\widehat\Sigma}(t)-h_\Sigma(t)
 =(t+t^2+\cdots+t^{r-1})h_{\Sigma_\tau}(t).
\]

By \cite[Proposition~4.17]{AP}, every star subdivision
is projective. (In the terminology of \cite[Sections~4.2.3
and~4.3]{AP}, star subdivisions are called blow-ups and
projective subdivisions are called regular subdivisions.) The same fact can be seen from the proof of \cite[Proposition~11.1.6(c)]{CLS},
whose strict convexity argument also applies to
nonrational fans. 
We may therefore apply the local Hodge index formula of
Proposition~\ref{prop2} to get
\[
 \sgn(W_\tau^r,B_\tau)=\lambda_{\pi,\tau}(-1)
 =\begin{cases}
 -1,&r\text{ even},\\
 0,&r\text{ odd}.
 \end{cases}
\]
In particular, for even $r$, the local intersection pairing
on the one-dimensional space $W_\tau^r$ is negative definite.
In the proof of \cite[Proposition~6.1]{BRB}, the negative sign
is obtained by a calculation involving the Gysin map
\cite[Proposition~5.9]{BRB}.

Suppose now that $n$ is even. If $r$ is odd, then
$\dim\Sigma_\tau=n-r$ is odd, so
$\sgn(\Sigma_\tau)=h_{\Sigma_\tau}(-1)=0$.
Thus, for either parity of $r$, we recover from
\eqref{eq10} and \eqref{eq11} the two formulas of
\cite[Propositions~6.1 and~6.2]{BRB}
\[
 \begin{aligned}
 \sgn(\widehat\Sigma)-\sgn(\Sigma)
 &=-\sgn(\Sigma_\tau),\\
 h_{\widehat\Sigma}(-1)-h_\Sigma(-1)
 &=-h_{\Sigma_\tau}(-1).
 \end{aligned}
\]

Assuming Theorem~\ref{thm1} in dimensions smaller than $n$,
the right-hand sides of these two identities agree. Hence
\[
 \sgn(\widehat\Sigma)=h_{\widehat\Sigma}(-1)
 \quad\Longleftrightarrow\quad
 \sgn(\Sigma)=h_\Sigma(-1).
\]
Bressler and Robayo Bargans use this equivalence to reduce
the proof of \cite[Theorem~6.3]{BRB} to the case of the fan
of projective space by a sequence of star subdivisions
and their inverses.
Note that for each such star subdivision, $\tau$ is the only
nonzero cone with $W_\tau\ne 0$. Moreover, if $r$ is odd,
then $W_\tau^r=0$, while if $r$ is even, the local intersection
pairing on $W_\tau^r\simeq\R$ is negative definite, since
$\lambda_{\pi,\tau}(-1)=-1$.
On the other hand, in our proof of Theorem~\ref{thm1}
we start with an arbitrary complete fan $\Sigma$ and
apply the decomposition theorem to a single subdivision
$\pi\colon\widehat\Sigma\to\Sigma$ with $\widehat\Sigma$
projective. In this case, we may have $W_\sigma\ne0$
for several cones $\sigma\ne0$. Moreover, if $\Sigma$
is nonsimplicial, even a star subdivision may have an
indefinite local intersection pairing (e.g., see Example~\ref{ex3}).


\section{Stanley's polynomials}\label{sec:stanley}

\subsection{From the stalks to the global signature}

For each cone $\sigma\in\Sigma$, let
\[
 g_\sigma(t)=\sum_{j\ge0}
 \dim_\R\bigl(\overline{(\cL_\Sigma)_\sigma}\bigr)^{2j}\,t^j
\]
be the Poincar\'e polynomial of the reduced stalk of
$\cL_\Sigma$ at $\sigma$. In particular, $g_0(t)=1$ and
$g_\sigma(t)=1$ for every simplicial cone $\sigma$.

For $\sigma\ne0$, let $P=\sigma\cap\{\alpha=1\}$ be a hyperplane
section of $\sigma$, where $\alpha$ is a linear function on
$\Span(\sigma)$ which is positive on $\sigma\setminus\{0\}$.
By the results of Bressler--Lunts
\cite[Sections~7.3, 7.5, 7.6]{BL}, together with
Karu's Hard Lefschetz theorem
\cite[Theorem~0.1]{KaruHL} (see also
\cite[Theorem~1.1]{BLHR}), $g_\sigma(t)$ coincides with
Stanley's $g$-polynomial of the polytope $P$.

Recall that the faces of $P$, including the empty face,
correspond to the faces of $\sigma$ under the correspondence
$\tau\mapsto\tau\cap P$, with
$\dim(\tau\cap P)=\dim\tau-1$. Thus Stanley's recursion
\cite[Section~2]{Stanley} takes the following form for a
cone $\sigma$ of dimension $d>0$:
\begin{equation}\label{eq17}
 g_\sigma(t)=\operatorname{trunc}_{<d/2}
 \left((1-t)\sum_{\tau\prec\sigma}
 (t-1)^{d-1-\dim\tau}g_\tau(t)\right),
\end{equation}
where $\operatorname{trunc}_{<d/2}f(t)$ denotes the sum of
the terms of $f(t)$ of degree strictly less than $d/2$.

For a complete fan $\Sigma$ of dimension $n$, combining
the local-global formula of Bressler--Lunts
\cite[Proposition~7.7]{BL} with the identification of the
local intersection cohomology polynomials with Stanley's
$g$-polynomials \cite[Section~7.6]{BL}, we obtain
\begin{equation}\label{eq18}
 h_\Sigma(t)=\sum_{\sigma\in\Sigma}
 (t-1)^{n-d_\sigma}g_\sigma(t).
\end{equation}
Evaluating \eqref{eq18} at $t=-1$ and applying
Theorem~\ref{thm1}, we obtain
\begin{equation}\label{eq19}
 \sgn(\Sigma)=\sum_{\sigma\in\Sigma}
 (-2)^{n-d_\sigma}g_\sigma(-1).
\end{equation}
In particular, the signature of a complete fan depends
only on its face poset.

For the normal fan of a polytope, \eqref{eq19} specializes
to the formula of the second author in  \cite{Wood}.


\subsection{The local $h$-polynomial of a subdivision}

We have seen that $g_\sigma(t)$ coincides with Stanley's
$g$-polynomial of a hyperplane section $P$ of $\sigma$.
There is a similar interpretation of the multiplicity
polynomial $\lambda_{\pi,\sigma}(t)$ in terms of the
subdivision of $P$ induced by $\pi$.

Recall that a polyhedral subdivision $\mathcal S$ of a
polytope $P$ is a finite collection of polytopes, called
cells, whose union is $P$, such that every face of a cell
belongs to $\mathcal S$ and any two cells are either
disjoint or intersect in a common face.

Let $\pi\colon\widehat\Sigma\to\Sigma$ be a subdivision
and fix a nonzero cone $\sigma\in\Sigma$. For a hyperplane
section $P=\sigma\cap\{\alpha=1\}$ as above, the intersections
$\gamma\cap P$, with $\gamma\in\widehat\sigma$, form a
polyhedral subdivision $\mathcal S$ of $P$. The map
$\gamma\mapsto\gamma\cap P$ is a bijection between the
cones of $\widehat\sigma$ and the cells of $\mathcal S$.
The zero cone corresponds to the empty face. Each nonempty
cell corresponds to the cone over it with vertex at the origin.

We first recall the definition of the $h$-polynomial of
$\mathcal S$, see \cite{KS}. For $0\ne\gamma\in\widehat\sigma$, let $F=\gamma\cap P$
be the corresponding cell of $\mathcal S$. Recall that
$\pi(\gamma)=\sigma$ if and only if
$\operatorname{relint}\gamma\subseteq\operatorname{relint}\sigma$.
In this case, intersecting with the hyperplane $\{\alpha=1\}$,
we obtain $\operatorname{relint}F\subseteq\operatorname{relint}P$.
On the other hand, if $\pi(\gamma)=\tau\prec\sigma$, then
$F\subseteq\tau\cap P\subseteq\partial P$.
Thus the cells of $\mathcal S$ which are not contained in
the boundary of $P$ correspond to the cones $\gamma$ for
which $\pi(\gamma)=\sigma$.
In our notation, the $h$-polynomial
of $\mathcal S$ is defined by
\[
 h(\mathcal S;t):=\sum_{\pi(\gamma)=\sigma}
 (t-1)^{\dim\sigma-\dim\gamma}g_\gamma(t).
\]

To isolate the contribution of $P$ itself to $h(\mathcal S;t)$,
we also need to consider the subdivisions induced on its
proper faces. For each face $\tau$ of $\sigma$, let
$Q_\tau=\tau\cap P$ be the corresponding face of $P$.
In particular, $Q_0=\emptyset$ and $Q_\sigma=P$.
The induced subdivision $\mathcal S|_{Q_\tau}$ consists
of all cells of $\mathcal S$ contained in $Q_\tau$,
and its $h$-polynomial is defined by the same formula
with $\sigma$ replaced by $\tau$.
For $\nu\preceq\tau$, let $\tau/\nu$ denote the image of
$\tau$ under the quotient map
$\Span(\tau)\to\Span(\tau)/\Span(\nu)$.
The faces of $\tau/\nu$ correspond to the faces
$Q$ of $P$ satisfying $Q_\nu\subseteq Q\subseteq Q_\tau$.
Thus $g_{\tau/\nu}(t)$ is the $g$-polynomial of this
interval of faces.

We denote by $\ell_P(\mathcal S;t)$ the local $h$-polynomial
of the subdivision $\mathcal S$ of $P$ and, more generally,
by $\ell_{Q_\tau}(\mathcal S|_{Q_\tau};t)$ the local
$h$-polynomial of the subdivision induced on each face
$Q_\tau$ of $P$.
Following \cite{KS}, we define these polynomials recursively.
We set $\ell_\emptyset=1$ and require that for every
nonempty face $Q_\tau$ of $P$, including $P$ itself,
\begin{equation}\label{eq20}
 h(\mathcal S|_{Q_\tau};t)
 =\sum_{\nu\preceq\tau}
 \ell_{Q_\nu}(\mathcal S|_{Q_\nu};t)\,g_{\tau/\nu}(t).
\end{equation}
Since $g_{\tau/\tau}(t)=1$, the term corresponding to
$\nu=\tau$ is $\ell_{Q_\tau}(\mathcal S|_{Q_\tau};t)$,
while all other terms involve only the local $h$-polynomials
of the subdivisions induced on the proper faces of $Q_\tau$.
We can therefore compute the local $h$-polynomials in order
of increasing face dimension.

In particular, taking $\tau=\sigma$ in \eqref{eq20} and
recalling that $Q_\sigma=P$, we obtain
\[
 \ell_P(\mathcal S;t)=h(\mathcal S;t)-
 \sum_{\nu\prec\sigma}
 \ell_{Q_\nu}(\mathcal S|_{Q_\nu};t)\,g_{\sigma/\nu}(t).
\]

We now return to the decomposition \eqref{eq4}.
By \cite{Tsang}, the coefficient of $t^j$ in
$\ell_P(\mathcal S;t)$ is the multiplicity of
$\cL^\sigma(-2j)$ in $\pi_*\cL_{\widehat\Sigma}$.
In other words,
\begin{equation}\label{eq21}
 \ell_P(\mathcal S;t)
 =\sum_{j\ge0}\dim_\R W_\sigma^{2j}\,t^j
 =\lambda_{\pi,\sigma}(t).
\end{equation}
Evaluating \eqref{eq21} at $t=-1$ and applying
Theorem~\ref{thm2}, we obtain
\[
 \ell_P(\mathcal S;-1)
 =\sgn(W_\sigma^{d_\sigma},B_\sigma).
\]
Moreover, this formula applies to any polyhedral subdivision
$\mathcal S$ of a polytope $P$. Indeed, embed $P$ in a
hyperplane that does not contain the origin. The cones
from the origin over the nonempty cells of $\mathcal S$ subdivide
the cone over $P$, and intersecting them with the
hyperplane recovers the original subdivision.

\section{The Hodge index theorem}\label{sec:hodge}

\subsection{The Hodge structure on intersection cohomology}

Let $X$ be a complete complex algebraic variety of pure
dimension $n$. The intersection cohomology group
$\IH^k(X;\R)$ carries a pure Hodge structure of weight $k$.
Denoting its Hodge numbers by $h^{p,q}$, with $p+q=k$,
we define the intersection cohomology $\chi_y$-polynomial
of $X$ by
\[
 \chi_y^{\IH}(X):=\sum_{p,q}(-1)^q h^{p,q}y^p.
\]
The Hodge index theorem for intersection cohomology
\cite{MSS}, \cite[(6)]{FPS} asserts that
\[
 \sgn(X)=\chi_1^{\IH}(X),
\]
where $\sgn(X)$ denotes the signature of the intersection
pairing on $\IH^n(X;\R)$ for $n$ even, and is zero for
$n$ odd.

For a complete rational fan $\Sigma$ of dimension $n$, the
intersection cohomology of the associated toric variety
$X_\Sigma$ vanishes in odd degrees and is pure of type
$(p,p)$ in degree $2p$, e.g., see 
\cite[Theorem~3.6 and Remark~3.8]{dCMM}.
Since $\IH^\bullet(X_\Sigma;\R)\simeq\IH^\bullet(\Sigma)$
as graded vector spaces \cite{BBFK}, we obtain
\[
 \chi_y^{\IH}(X_\Sigma)
 =\sum_{p=0}^n(-1)^p b_p(\Sigma)y^p=h_\Sigma(-y).
\]
In particular, the Hodge index theorem yields
\[
 \sgn(X_\Sigma)=h_\Sigma(-1).
\]
For the normal fan of a full-dimensional lattice polytope,
the first author and Sch\"urmann \cite{MS} used the Hodge
index theorem to express the signature of $X_\Sigma$ in
terms of Stanley's $g$-polynomials, as in \eqref{eq19}.
See also \cite{MW} for complete toric varieties.

This suggests the following definition for an arbitrary
complete real fan $\Sigma$ of dimension $n$.
We equip $\IH^{2p}(\Sigma)$ with the unique pure real
Hodge structure of weight $2p$ and type $(p,p)$.
Multiplication by a conewise linear function has type $(1,1)$,
since it raises the degree by two.
Let $\R(-n)$ denote the real Tate line of type $(n,n)$.
The intersection pairing
\[
 B_\Sigma\colon\IH^{2p}(\Sigma)\otimes_\R
 \IH^{2(n-p)}(\Sigma)\longrightarrow\R(-n)
\]
is a morphism of real Hodge structures, since both sides
have type $(n,n)$.

With this choice of Hodge structure, we have
$h^{p,p}=b_p(\Sigma)$ and $h^{p,q}=0$ for $p\ne q$.
Hence, as in the rational case,
\[
 \chi_y^{\IH}(\Sigma):=\sum_{p,q}(-1)^q h^{p,q}y^p
 =\sum_{p=0}^n(-1)^p b_p(\Sigma)y^p=h_\Sigma(-y).
\]

Similarly, for any subdivision
$\pi\colon\widehat\Sigma\to\Sigma$ of a real fan and
any $\sigma\in\Sigma$, we equip $W_\sigma^{2j}$ with
the pure real Hodge structure of type $(j,j)$. Its
contribution to the $\chi_y$-polynomial of the graded
space $W_\sigma$ is $(-1)^j\dim_\R W_\sigma^{2j}y^j$.
Thus
\[
 \chi_y(W_\sigma):=
 \sum_{j\ge0}(-1)^j\dim_\R W_\sigma^{2j}y^j
 =\lambda_{\pi,\sigma}(-y).
\]
If $\Sigma$ is complete, each summand
\[
 W_\sigma^{2j}\otimes_\R\IH^{2(p-j)}(\Sigma_\sigma)
\]
in the decomposition \eqref{eq9} of
$\IH^{2p}(\widehat\Sigma)$ has type $(p,p)$.
Thus \eqref{eq9} is a decomposition of real Hodge structures.

We can now formulate Theorems~\ref{thm1} and~\ref{thm2}
as global and local Hodge index theorems, respectively.

\begin{corollary}[Combinatorial Hodge index theorem]\label{cor2}
For every complete real fan $\Sigma$, we have
\[
 \sgn(\Sigma)=\chi_1^{\IH}(\Sigma).
\]
For any subdivision $\pi\colon\widehat\Sigma\to\Sigma$
of a real fan and any $\sigma\in\Sigma$, we have
\[
 \sgn(W_\sigma^{d_\sigma},B_\sigma)=\chi_1(W_\sigma).
\]
Moreover, if $\Sigma$ is complete, then
\[
 \chi_y^{\IH}(\widehat\Sigma)=
 \sum_{\sigma\in\Sigma}
 \chi_y(W_\sigma)\chi_y^{\IH}(\Sigma_\sigma).
\]
\end{corollary}

\begin{proof}
The first two identities follow from
Theorems~\ref{thm1} and~\ref{thm2}, respectively, since
\[
 \chi_1^{\IH}(\Sigma)=h_\Sigma(-1),
 \quad
 \chi_1(W_\sigma)=\lambda_{\pi,\sigma}(-1).
\]
The last identity follows from \eqref{eq10} by substituting
$t=-y$. At $y=1$ we recover the signature formula
\eqref{eq11}.
\end{proof}


\section{Small and semismall subdivisions}\label{sec:sign}

For a complete simplicial fan $\Sigma$, the formulas
\eqref{eq18} and \eqref{eq19} express the $h$-polynomial
and the signature in terms of the numbers of cones of
each dimension. It is therefore natural to ask under
what conditions we can compute these invariants of a
nonsimplicial fan by passing to a simplicial subdivision.


\subsection{Local intersection pairings for semismall subdivisions}
Let $\pi\colon\widehat\Sigma\to\Sigma$ be a subdivision
with $\widehat\Sigma$ simplicial. Recall that $\pi(\gamma)$
is the smallest cone of $\Sigma$ containing $\gamma$.
We call $\pi$ semismall if
\begin{equation}\label{eq23}
 2\dim\gamma\ge\dim\sigma
 \quad\text{whenever }\pi(\gamma)=\sigma\ne0.
\end{equation}
We say that $\pi$ is small if all the inequalities in \eqref{eq23} are strict.

For a rational subdivision, these definitions agree with
the usual ones for the associated toric map
$f\colon X_{\widehat\Sigma}\to X_\Sigma$.
Indeed, if $\pi(\gamma)=\sigma$, the restriction
$f\colon O_\gamma\to O_\sigma$ is surjective with fibers
of dimension
\[
 \dim O_\gamma-\dim O_\sigma=\dim\sigma-\dim\gamma.
\]
Since $f^{-1}(O_\sigma)$ is the union of the orbits
$O_\gamma$ with $\pi(\gamma)=\sigma$, for any
$x\in O_\sigma$ we have
\[
 \dim f^{-1}(x)
 =\max_{\pi(\gamma)=\sigma}(\dim\sigma-\dim\gamma).
\]
Thus \eqref{eq23} is equivalent to
\[
 2\dim f^{-1}(x)\le\operatorname{codim}O_\sigma
 \quad\text{for all }x\in O_\sigma,\quad \sigma\ne0.
\]

In \cite[Remark~4.25]{KaruRel}, Karu observes that if
$\pi$ is small, then
\[
 \pi_*\cL_{\widehat\Sigma}\simeq\cL_\Sigma.
\]
In particular, for complete fans, small subdivisions
preserve the $h$-polynomial and hence, by
Theorem~\ref{thm1}, the signature.

More generally, Karu shows in the same remark that if
$\pi$ is semismall, then each multiplicity space $W_\sigma$
is concentrated in degree $d_\sigma$ in our notation.
If $\pi$ is also projective, the relative Hodge--Riemann
relations imply that the local intersection pairings
are definite. As Karu points out, his proof requires the
existence of a relatively strictly convex function, even
though no such function enters the definition of these
pairings.

The local Hodge index theorem (Theorem~\ref{thm2}) allows
us to remove the projectivity assumption. We also compute
the ranks of the local intersection pairings by counting
the cones for which equality holds in \eqref{eq23}.

\begin{proposition}\label{prop5}
Let $\pi\colon\widehat\Sigma\to\Sigma$ be a semismall
subdivision with $\widehat\Sigma$ simplicial. For every
nonzero cone $\sigma\in\Sigma$, the multiplicity space
$W_\sigma$ is concentrated in degree $d_\sigma$, and
\[
 \dim_\R W_\sigma^{d_\sigma}
 =\#\{\gamma\in\widehat\Sigma\mid \pi(\gamma)=\sigma, 
                       \ 2\dim\gamma=d_\sigma\}.
\]
In particular, $W_\sigma=0$ if $d_\sigma$ is odd.
If $d_\sigma$ is even, the form $(-1)^{d_\sigma/2}B_\sigma$
on $W_\sigma^{d_\sigma}$ is positive definite.
\end{proposition}

\begin{proof}
Fix $0\ne\sigma\in\Sigma$ and let $d=d_\sigma$.
Let $\mathcal S$ be the subdivision of a hyperplane section
$P$ of $\sigma$ induced by $\widehat\sigma$. We compare
two expressions for $h(\mathcal S;t)$ to compute its local
$h$-polynomial $\lambda_{\pi,\sigma}(t)$.

Since $\widehat\Sigma$ is simplicial, $g_\gamma(t)=1$
for every $\gamma\in\widehat\Sigma$. Hence, by the
definition of $h(\mathcal S;t)$ together with  \eqref{eq20} and \eqref{eq21}, we have
\begin{equation}\label{seq}
 \begin{aligned}
 h(\mathcal S;t)
 &=\sum_{\pi(\gamma)=\sigma}(t-1)^{d-\dim\gamma}=\lambda_{\pi,\sigma}(t)+
   \sum_{\nu\prec\sigma}
   \lambda_{\pi,\nu}(t)g_{\sigma/\nu}(t),
 \end{aligned}
\end{equation}
where in the second equality we have separated the term
for $\nu=\sigma$, since $g_{\sigma/\sigma}(t)=1$.

Since $\pi$ is semismall, each summand $(t-1)^{d-\dim\gamma}$
in the first expression for $h(\mathcal S;t)$ has degree
at most $d/2$, with equality if and only if
$2\dim\gamma=d$. Thus $\deg h(\mathcal S;t)\le d/2$
and, for $d$ even, the coefficient of $t^{d/2}$ is the
number of cones $\gamma$ for which equality holds in
\eqref{eq23} over $\sigma$, since each such summand
has leading coefficient one.

Since all the polynomials in the second
expression of $ h(\mathcal S;t)$ in \eqref{seq} have nonnegative coefficients, we obtain
\[
 \deg\lambda_{\pi,\sigma}(t)
 \le\deg h(\mathcal S;t)\le d/2.
\]
Thus $W_\sigma^{2j}=0$ for $2j>d$, and by duality
 also for $2j<d$. This proves the concentration
in degree $d$.

If $d$ is odd, then $W_\sigma^d=0$ since $W_\sigma$
is concentrated in even degrees. Moreover, there are
no cones $\gamma$ satisfying $2\dim\gamma=d$.
This proves the dimension formula for odd $d$.

Suppose now that $d=2k$. To prove the dimension formula,
it remains to show that the coefficients of $t^k$ in
$h(\mathcal S;t)$ and $\lambda_{\pi,\sigma}(t)$ coincide.
Indeed, for every proper face $\nu$ of $\sigma$, we have
\[
 \deg\lambda_{\pi,\nu}(t)\le\frac{d_\nu}{2},
 \quad
 \deg g_{\sigma/\nu}(t)<\frac{2k-d_\nu}{2}.
\]
The first inequality follows from the degree bound 
proved above, applied to $\nu$, with $\lambda_{\pi,0}(t)=1$
for the zero cone. The second follows from \eqref{eq17},
since $\dim(\sigma/\nu)=2k-d_\nu$.
Hence every product indexed by a proper face of $\sigma$
has degree strictly less than $k$. Comparing the
coefficients of $t^k$, we conclude that
\[
 \dim_\R W_\sigma^{2k}
 =\#\{\gamma\in\widehat\Sigma\mid \pi(\gamma)=\sigma,\ 
                              \dim\gamma=k\}.
\]

Finally, since $\lambda_{\pi,\sigma}(t)=\dim_\R W_\sigma^{2k}\,t^k$,
Theorem~\ref{thm2} yields
\[
 \sgn(W_\sigma^{2k},B_\sigma)
 =\lambda_{\pi,\sigma}(-1)
 =(-1)^k\dim_\R W_\sigma^{2k}.
\]
Hence $(-1)^kB_\sigma$ is positive definite.
\end{proof}

\begin{remark}
In the rational case, Proposition~\ref{prop5} has a
geometric interpretation in terms of the relevant strata
of the semismall toric map
$f\colon X_{\widehat\Sigma}\to X_\Sigma$.
Recall that, in the terminology of de Cataldo--Migliorini
 \cite[Definition~2.1.4]{dCM},
an orbit $O_\sigma$ is a relevant stratum if
\[
 2\dim f^{-1}(x)=\operatorname{codim}O_\sigma,
 \quad x\in O_\sigma.
\]
By the fiber dimension formula above, $O_\sigma$ is
relevant if and only if there exists a cone
$\gamma\in\widehat\Sigma$ with $\pi(\gamma)=\sigma$
and $2\dim\gamma=d_\sigma$.
For $\sigma\ne0$, Proposition~\ref{prop5} shows that
the number of such cones is $\dim_\R W_\sigma^{d_\sigma}$
and that $W_\sigma$ is concentrated in degree $d_\sigma$.
The same holds for $\sigma=0$, since only the zero cone
maps to $0$ and $W_0=\R$ in degree zero.
Thus $O_\sigma$ is relevant if and only if $W_\sigma\ne0$.
Moreover, the irreducible components of maximal dimension
of the fiber over a relevant stratum are the closures of
the tori $O_\gamma\cap f^{-1}(x)$ corresponding to such
cones $\gamma$ \cite[Proposition~2.7(ii)]{dCMM}.
Their number is therefore $\dim_\R W_\sigma^{d_\sigma}$.
Proposition~\ref{prop5} can thus be viewed as a combinatorial
analogue of the decomposition theorem for semismall maps
and of the fact that the intersection pairings associated
with relevant strata are definite
\cite[Theorem~2.2.3 and Remark~2.2.4]{dCM}.
\end{remark}

\subsection{The signature and the Charney--Davis conjecture}
We now turn to the question of the sign of the signature
of a complete simplicial fan, which is the main subject
of the paper of Bressler--Robayo Bargans \cite{BRB}.
As we explain below, this question is closely related to several
conjectures in combinatorics and topology. In particular,
assuming the Charney--Davis conjecture \cite{CD}, we use
Proposition~\ref{prop5} to establish a monotonicity property
of the signature under semismall subdivisions.

Let $\Sigma$ be a complete simplicial fan of dimension $2m$
and let $K$ be the triangulation of $S^{2m-1}$ obtained by
intersecting $\Sigma$ with the unit sphere. $K$ is called flag if every set of pairwise
adjacent vertices spans a simplex. For example, the boundary of a triangle is not flag, but the boundary of a square is flag. Assume that $K$ is flag. 

For each face $F$ of the simplicial complex $K$, let $|F|$
denote the number of its vertices. The $h$-polynomial of
$K$ is defined by
\[
 h_K(t)=\sum_{F\in K}(t-1)^{\dim K+1-|F|},
\]
where the sum includes the empty face, with $|\emptyset|=0$.
The faces of $K$ with $j$ vertices are in bijection with
the $j$-dimensional cones of $\Sigma$, with the empty face
corresponding to the zero cone. Since $\dim K=2m-1$ and
$g_\sigma(t)=1$ for every cone $\sigma$ of the simplicial
fan $\Sigma$, it follows from \eqref{eq18} that
$h_K(t)=h_\Sigma(t)$. Thus, by Theorem~\ref{thm1},
the Charney--Davis conjecture \cite[Section~7.2]{CD}
for $K$ amounts to the inequality
\begin{equation}\label{eq22}
 (-1)^m\sgn(\Sigma)=(-1)^m h_K(-1)\ge0.
\end{equation}

The role of the flag assumption is already apparent in
dimension two. Indeed, if $\Sigma$ has $r$ rays, then $K$ is
combinatorially isomorphic to the boundary of an $r$-gon. For $r=3$, the three vertices
are pairwise adjacent but do not span a $2$-simplex in $K$,
whereas for $r\ge4$ no three vertices are pairwise adjacent.
Thus $K$ is flag if and only if $r\ge4$. On the other hand,
since $\Sigma$ has $r$ two-dimensional cones, by \eqref{eq18}
we have
\[
 h_\Sigma(t)=(t-1)^2+r(t-1)+r=1+(r-2)t+t^2,
\]
so that (with $m=1$)
\[
 -\sgn(\Sigma)=-h_\Sigma(-1)=r-4.
\]
Hence, in dimension two, the Charney--Davis inequality
is equivalent to the flag condition.

In higher dimensions, a large class of flag complexes
arises from barycentric subdivisions. Indeed, the vertices
of a barycentric subdivision correspond to nonempty faces
of the original complex, and two vertices are adjacent
if and only if the corresponding faces are comparable
under inclusion. Thus any set of pairwise adjacent vertices
corresponds to a chain of faces and hence spans a simplex.

Let $\pi\colon\widehat\Sigma\to\Sigma$ be a semismall
subdivision with $\widehat\Sigma$ simplicial. For each
nonzero cone $\sigma$ of even dimension, let
\[
 r_\sigma=\#\{\gamma\in\widehat\Sigma\mid \pi(\gamma)=\sigma,
                    \ 2\dim\gamma=d_\sigma\}.
\]
By Proposition~\ref{prop5}, the local signature at $\sigma$
is $(-1)^{d_\sigma/2}r_\sigma$, while the local signatures
at odd-dimensional cones vanish. Multiplying \eqref{eq11}
by $(-1)^m$, we therefore obtain
\begin{equation}\label{eq24}
 (-1)^m\bigl(\sgn(\widehat\Sigma)-\sgn(\Sigma)\bigr)
 =
 \sum_{\substack{0\ne\sigma\in\Sigma\\
                  d_\sigma\ \mathrm{even}}}
 r_\sigma\,(-1)^{m-d_\sigma/2}\sgn(\Sigma_\sigma).
\end{equation}

Assume now that the Charney--Davis conjecture holds.
For each nonzero cone $\sigma\in\Sigma$ of even dimension
$d_\sigma<2m$, the triangulation associated to the quotient
star $\Sigma_\sigma$ is combinatorially isomorphic to the
link in $K$ of the simplex corresponding to $\sigma$.
Since links of flag complexes are themselves flag and
$\dim\Sigma_\sigma=2m-d_\sigma$, applying the conjecture
to this link yields
\[
 (-1)^{m-d_\sigma/2}\sgn(\Sigma_\sigma)\ge0.
\]
The same inequality holds for every maximal cone $\sigma$,
since in this case $d_\sigma=2m$ and $\sgn(\Sigma_\sigma)=1$.
Thus every summand on the right-hand side of \eqref{eq24}
is nonnegative. Combining \eqref{eq22} and \eqref{eq24},
we have therefore proved the following.

\begin{corollary}\label{cor:CD}
Assume that the Charney--Davis conjecture holds.
Let $\Sigma$ be a complete simplicial fan of dimension $2m$
whose associated triangulation of $S^{2m-1}$ is flag.
Then for any semismall subdivision
$\pi\colon\widehat\Sigma\to\Sigma$ with $\widehat\Sigma$
simplicial, we have
\[
 (-1)^m\sgn(\widehat\Sigma)\ge
 (-1)^m\sgn(\Sigma)\ge0,
\]
even if the triangulation associated to $\widehat\Sigma$
is not flag.
\end{corollary}


The Charney--Davis conjecture is a special case of a stronger
conjecture of Gal concerning the coefficients of the
$h$-polynomial with respect to a different basis.
Indeed, since $h_K(t)=h_\Sigma(t)$, Poincar\'e duality yields
\[
 h_K(t)=t^{2m}h_K(t^{-1}).
\]
The vector space of polynomials satisfying this symmetry
has dimension $m+1$, since the coefficients of $1,t,\ldots,t^m$
specify all the remaining coefficients. Moreover, the
$m+1$ polynomials
\[
 t^j(1+t)^{2m-2j},\quad 0\le j\le m,
\]
satisfy the same symmetry and are linearly independent,
since their lowest degree terms are $t^j$, respectively.
They therefore form a basis of this vector space, so
$h_K(t)$ admits a unique expansion
\[
 h_K(t)=\sum_{j=0}^m\gamma_j t^j(1+t)^{2m-2j}.
\]
The vector $(\gamma_0,\ldots,\gamma_m)$ is called the
$\gamma$-vector of $K$.
Gal's conjecture \cite[Conjecture~2.1.7]{Gal} asserts that
$\gamma_j\ge0$ for all $0\le j\le m$. Since only the term
corresponding to $j=m$ survives at $t=-1$, we obtain
\[
 (-1)^m\sgn(\Sigma)=(-1)^m h_K(-1)=\gamma_m.
\]
Thus the Charney--Davis conjecture amounts to the
nonnegativity of the last entry of the $\gamma$-vector.

The Charney--Davis conjecture also follows from Singer's
conjecture on the $L^2$-Betti numbers of closed aspherical
manifolds. In fact, by the construction of Charney--Davis \cite[Section~6]{CD}, there exists a closed aspherical
cubical manifold $M$ of dimension $2m$ such that the link
of every vertex is isomorphic to $K$ (see also \cite{DO}).
In particular, the $j$-dimensional cubes containing a fixed
vertex are in bijection with the $j$-dimensional cones of
$\Sigma$. If $M$ has $N$ vertices, then counting each
$j$-dimensional cube at its $2^j$ vertices and using
\eqref{eq19} yields
\[
 \chi(M)=N\sum_{\sigma\in\Sigma}
          \frac{(-1)^{d_\sigma}}{2^{d_\sigma}}
        =\frac{N}{2^{2m}}\sgn(\Sigma).
\]
Singer's conjecture \cite[Conjecture~0.3]{DO} predicts that
the $L^2$-Betti numbers of $M$ vanish outside the middle
dimension. By Atiyah's $L^2$-Euler characteristic formula
\cite[Section~3.3.6]{DO}, this would imply
\[
 (-1)^m\sgn(\Sigma)
 =\frac{2^{2m}}{N}(-1)^m\chi(M)
 =\frac{2^{2m}}{N}b_m^{(2)}(M)\ge0.
\]


\section{Examples}\label{sec:examples}

We first consider three star subdivisions of complete
four-dimensional fans. In all three cases, the dimension
of the middle intersection cohomology increases, whereas
the signature remains unchanged, decreases, or increases,
respectively.

\begin{example}\label{ex1}
Consider the star subdivision of a complete simplicial fan
of dimension four at a three-dimensional cone $\tau$.
By \eqref{eq15}, $\lambda_{\pi,\tau}(t)=t+t^2$.
Since $\Sigma_\tau$ is a complete fan of dimension one,
it consists of the zero cone and two rays, so by
\eqref{eq18} we have $h_{\Sigma_\tau}(t)=(t-1)+2=1+t$.
 Hence
\[
 h_{\widehat\Sigma}(t)-h_\Sigma(t)
 =(t+t^2)(1+t)=t+2t^2+t^3.
\]
In particular, the dimension of the middle intersection
cohomology increases by two, while the signature remains
unchanged.

We can see this directly from the perverse filtration on
$H=\IH^4(\widehat\Sigma)$. The two additional summands
in \eqref{eq9} are
\[
 W_\tau^2\otimes_\R\IH^2(\Sigma_\tau)
 \quad\text{and}\quad
 W_\tau^4\otimes_\R\IH^0(\Sigma_\tau).
\]
Both are one-dimensional, of perverse degrees $2-3=-1$
and $4-3=1$, respectively. By Lemma~\ref{lem1}, the induced
intersection pairing on the associated graded space
vanishes on each of these summands and pairs them perfectly
with one another. Thus, in suitable bases, the matrix of
the pairing on their direct sum is
\[
 \begin{pmatrix}
 0&1\\
 1&0
 \end{pmatrix}.
\]
Since this matrix has eigenvalues $1$ and $-1$, the two
additional summands contribute zero to the signature,
while the pairing on $\Gr_0^P H$ is unchanged.
\end{example}

\begin{example}\label{ex2}
Let $\Sigma$ be the fan of cones over the proper faces of
a $4$-simplex containing the origin in its interior. We now
consider the star subdivision $\pi\colon\widehat\Sigma\to\Sigma$
at the cone $\sigma$ over one of the tetrahedral facets.

Since $\sigma$ is maximal, the quotient fan $\Sigma_\sigma$
consists only of the zero cone, so $h_{\Sigma_\sigma}(t)=1$.
By \eqref{eq10} and \eqref{eq15},
\[
 h_{\widehat\Sigma}(t)-h_\Sigma(t)
 =\lambda_{\pi,\sigma}(t)=t+t^2+t^3.
\]
Thus the dimension of the middle intersection cohomology
increases by one. Since $\lambda_{\pi,\sigma}(-1)=-1$, the
signature decreases by one. It also follows from  Theorem~\ref{thm2} that the form $B_\sigma$ is negative definite on the one-dimensional space $W_\sigma^4$.
\end{example}

\begin{example}\label{ex3}
We replace the $4$-simplex in Example~\ref{ex2} by the
$4$-cube $[-1,1]^4$. Let $\Sigma$ be the fan of cones over
its proper faces and let $\sigma$ be the cone over a cubical
facet $F$. Consider the star subdivision
$\pi\colon\widehat\Sigma\to\Sigma$ at $\sigma$ with respect
to the ray $\rho$ through the center of $F$.

As in Example~\ref{ex2}, since $\sigma$ is maximal and
all other cones of $\Sigma$ are unchanged, \eqref{eq10}
yields
\[
 h_{\widehat\Sigma}(t)-h_\Sigma(t)
 =\lambda_{\pi,\sigma}(t).
\]
However, $\sigma$ is now nonsimplicial, so we cannot apply
\eqref{eq15}. Instead, we compute the difference of the
two $h$-polynomials using \eqref{eq18}. By symmetry, it
suffices to compute the coefficients of $t^3$ and $t^2$
in this difference, since both $h$-polynomials have
degree four and constant term one.

The star subdivision replaces $\sigma$ by the cones
$\rho+\tau$, where $\tau$ runs over the proper faces
of $\sigma$, including the zero cone. Since a generator of $\rho$ lies
in the interior of $\sigma$, for every such $\tau$ we have
$\dim(\rho+\tau)=1+\dim\tau$. 
The cube $F$ has eight vertices, twelve edges and six
square faces. Thus the new cones consist of the ray
$\rho$, eight two-dimensional cones, twelve three-dimensional
cones and six four-dimensional cones.

To compute $h_{\widehat\Sigma}(t)-h_\Sigma(t)$ using
\eqref{eq18}, we observe that the contributions of the
cones common to both fans cancel. We must therefore add
the contributions of the new cones $\rho+\tau$ and
subtract the contribution of $\sigma$, which is the only
cone removed by the subdivision. Hence
\[
 h_{\widehat\Sigma}(t)-h_\Sigma(t)
 =\sum_{\tau\prec\sigma}
 (t-1)^{3-\dim\tau}g_{\rho+\tau}(t)-g_\sigma(t).
\]
For $\dim\tau\le2$, the cone $\tau$ is simplicial, hence
so is $\rho+\tau$. Thus $g_{\rho+\tau}(t)=1$ for all
new cones of dimension at most three. Using the above
count of these cones, we obtain
\[
\begin{aligned}
 h_{\widehat\Sigma}(t)-h_\Sigma(t)
 &=(t-1)^3+8(t-1)^2+12(t-1)+\sum_{\substack{\tau\prec\sigma\\\dim\tau=3}}
 g_{\rho+\tau}(t)-g_\sigma(t).
\end{aligned}
\]
By \eqref{eq17}, the $g$-polynomial of any four-dimensional
cone has degree at most one. Hence the coefficients of
$t^3$ and $t^2$ in the difference of the two $h$-polynomials
are those of
\[
 (t-1)^3+8(t-1)^2=t^3+5t^2-13t+7.
\]
It follows that
\[
 h_{\widehat\Sigma}(t)-h_\Sigma(t)
 =\lambda_{\pi,\sigma}(t)=t+5t^2+t^3.
\]
Thus the dimension of the middle intersection cohomology
increases by five, while the signature increases by three.
Moreover, $\dim_\R W_\sigma^4=5$ and, by
Theorem~\ref{thm2},
\[
 \sgn(W_\sigma^4,B_\sigma)
 =\lambda_{\pi,\sigma}(-1)=3.
\]
Hence a diagonalization of $B_\sigma$ on $W_\sigma^4$
has four positive squares and one negative square.
In particular, the local intersection pairing is indefinite.
\end{example}

\begin{example}\label{ex5}
In this example, we use Proposition~\ref{prop5} to compute
the $h$-polynomial and the signature of a four-dimensional
nonsimplicial fan without computing the $g$-polynomials
of its cones. The idea is to construct a small simplicial
subdivision, which preserves both invariants.

Let $Q$ be a convex pentagon. We first construct the
three-dimensional pyramid $P_a$ over $Q$ with vertex $a$,
and then the four-dimensional pyramid $P$ over $P_a$ with
vertex $b$. After a translation, we may assume that the
origin lies in the interior of $P$. Let $\Sigma$ be the
complete fan of cones over the proper faces of $P$.

The facets of $P$ are its base $P_a$ and the pyramids
with vertex $b$ over the six facets of $P_a$. Thus $P$
has seven facets:
\begin{itemize}
\item two pentagonal pyramids with common base $Q$ and
respective vertices $a$ and $b$,
\item five tetrahedra, each spanned by an edge of $Q$
together with $a$ and $b$.
\end{itemize}

Drawing two diagonals from the same vertex of $Q$ divides
the pentagon into three triangles. Joining each of these
triangles to $a$ and to $b$, respectively, subdivides
each pentagonal pyramid into three tetrahedra. We leave
the remaining five facets unchanged. Taking cones over
the resulting tetrahedra and their faces, we obtain a
simplicial subdivision $\pi\colon\widehat\Sigma\to\Sigma$.

We claim that $\pi$ is small. Indeed, no new rays are
introduced, and the only new two-dimensional cones are
those over the two diagonals of $Q$. Since each diagonal
meets the relative interior of $Q$, both cones map to
the three-dimensional cone over $Q$. Hence for each
of these cones $\gamma$ we have $2\dim\gamma=4>3=\dim\pi(\gamma)$. 
For $\dim\gamma\ge3$, the inequality follows from
$2\dim\gamma\ge6>4\ge\dim\pi(\gamma)$. 
Finally, for every nonzero cone common to both fans,
we have $\pi(\gamma)=\gamma$, proving the claim.

Since $\pi$ is small, 
Proposition~\ref{prop5} implies that $W_\sigma=0$
for every $\sigma\ne0$. Thus only the zero cone contributes
to \eqref{eq10}, and we obtain
\[
 h_\Sigma(t)=h_{\widehat\Sigma}(t).
\]

It remains to compute $h_{\widehat\Sigma}(t)$.
Since $P$ has seven vertices and its subdivided boundary
consists of $5+2\cdot3=11$ tetrahedra, $\widehat\Sigma$
has seven rays and eleven maximal cones. By symmetry,
\[
 h_{\widehat\Sigma}(t)=1+b_1t+b_2t^2+b_1t^3+t^4.
\]
In \eqref{eq18}, only the zero cone and the seven rays
contribute to the coefficient of $t^3$. Their contribution
is
\[
 (t-1)^4+7(t-1)^3,
\]
so $b_1=-4+7=3$. Moreover, since $\widehat\Sigma$ is
simplicial, evaluating \eqref{eq18} at $t=1$ counts the
maximal cones. Hence
\[
 11=h_{\widehat\Sigma}(1)=2+2b_1+b_2,
 \quad\text{so}\quad b_2=3.
\]
We conclude that
\[
 h_\Sigma(t)=1+3t+3t^2+3t^3+t^4.
\]
Finally, by Theorem~\ref{thm1},
\[
 \sgn(\Sigma)=h_\Sigma(-1)=1-3+3-3+1=-1.
\]
\end{example}

\medskip

\noindent\textbf{AI declaration.}
ChatGPT was used for reference checking, and to find the small simplicial subdivision of Example \ref{ex5}. The authors take full responsibility for the mathematical content of the paper and the final version of the manuscript.


\end{document}